\documentclass[11pt,a4paper]{amsart}
\usepackage[colorlinks=true, pdfstartview=FitV, linkcolor=blue, 
citecolor=blue]{hyperref}

\usepackage{amssymb,bbm,amscd,comment,enumerate}
\usepackage{microtype,xcolor}
\usepackage{graphicx,subcaption}
\usepackage{a4wide}

\theoremstyle{plain}
\newtheorem{theorem}{Theorem}[section]
\newtheorem{proposition}[theorem]{Proposition}
\newtheorem{lemma}[theorem]{Lemma}
\newtheorem{corollary}[theorem]{Corollary}

\theoremstyle{definition}
\newtheorem{remark}[theorem]{Remark}
\newtheorem{definition}[theorem]{Definition} 

\numberwithin{equation}{section}

\begin{document}

\title{Weighted digit sums and generalised Takagi functions}

\author{Michael Coons}
\author{Samuel Coyle}
\author{Dylan Wood}

\address{Aarhus University, Ny Munkegade 118, 8000 Aarhus C, Denmark, and \newline \hspace*{.3cm} California State University, 400 West First Street, Chico, California 95929, USA}
\email{mjc@math.au.dk, mjcoons@csuchico.edu}

\address{California State
  University, 400 West First
  Street, Chico, California 95929, USA} \email{drwood@csuchico.edu}

\address{University of Copenhagen, Universitetsparken 5, 2100 Copenhagen \O, Denmark} \email{wlt818@alumni.ku.dk}

\makeatletter
\@namedef{subjclassname@2020}{%
  \textup{2020} Mathematics Subject Classification}
\makeatother



 \date{\today}

\begin{abstract} In 1903, Takagi defined his celebrated function, which encodes information about binary sums. Its graph, commonly known as the Blancmange curve, is a canonical example of a self-similarity. In this paper, we introduce weighted versions of the relevant digit sums and study the resulting generalisations of the Takagi function. Our weightings allow for a host of new fractals; e.g., certain cases of complex weights produced closed generalised Takagi curves. As a further application, we apply our weightings to study the zeros of Littlewood polynomials.
\end{abstract}

\maketitle

\section{Introduction}


The Takagi function $\tau(x)$ is defined on the unit interval by $$\tau(x):=\sum_{n\geqslant 0} \frac{\|2^nx\|}{2^n},$$ where $\|\cdot\|$ denotes the distance to the nearest integer; see Takagi \cite{T1903}. By observing the inclusion of $\|2^nx\|$ in the definition, it is quite clear that the value of the Takagi function $\tau(x)$ is related to the binary expansion of the number $x$. Following the work of Mirsky \cite{M1949} and Trollope \cite{T1968}, and generalised to any positive integer base by Delange \cite{D1975}, this connection has been made explicit. Let $s_2(n)$ denote the sum of the binary digits of the number $n$, and set $\mathcal{S}_2(x):=\sum_{n\leqslant x}s_2(n)$. Then, for each positive integer $N$, \begin{equation}\label{eq:S2}\mathcal{S}_2(N)\,=\,\frac{N}{2}\log_2 N+N\left(1-\frac{\{\log_2 N\}}{2}-\frac{1}{2^{\{\log_2N\}+1}}\cdot\tau\Big(2^{\{\log_2 N\}}-1\Big)\right),\end{equation} where $\{x\}=x-\lfloor x\rfloor$ denotes the fractional part of $x$ ($x$ minus the integer part of $x$). For those of us who have worked with binary expansions, this relationship immediately tells us that the function $\tau(x)$ cannot have any hope to be smooth, though its continuity follows immediately from the definition. Indeed, this was exactly the point of Takagi's original short paper \cite{T1903}---to give a quick easy example of a nowhere-differentiable continuous function. After Takagi, similar properties were independently observed, first by Knopp \cite{K1918} in 1918, who showed that $\sum_{n\geqslant 0}a^n\|b^nx\|$ is nowhere-differentiable when $ab>4$, and later by van der Waerden \cite{vdW1930}, who proved the same result for $1/a=b=10$. Takagi's function corresponds to $1/a=b=2$. Both Takagi's and van der Waerden's results fall outside the conditions of Knopp's since $ab=1$ in both cases. More recently, Yu \cite{Y2020} studied the level sets for this generalisation, with the condition relaxed to $ab\geqslant 1$ with $a<1<b$. Further generalisations have appeared, though, to the best of our knowledge, always related to the distance to the nearest integer function $\|\cdot\|$. Such generalisations are often called `Takagi-van der Waerden' functions in the literature.

In this paper, we take a slightly different view. We generalise the Takagi function by considering different maps---other than $\|\cdot\|$---that are associated to the value of the integer $b\geqslant 2$ from Knopp's definition, which we view as the `base'. In particular, recall from the first sentence of this introduction, that the distance to the nearest integer, denoted $\|\cdot\|$, is used to define the Takagi function $\tau(x)$. The function $\|\cdot\|$ is a tent map; that is, the function $\|\cdot\|:[0,1]\to[0,1/2]$ defined by $$\|x\|:=\begin{cases} x & \mbox{if $x\in[0,1/2]$}\\ 1-x & \mbox{if $x\in[1/2,1]$,}\end{cases}$$ looks like a tent, albeit not a very interesting tent. In fact, since we view this function as a $1$-periodic function on all real numbers, maybe it is more appropriate to call it a `tents function'? But, we digress. In our generalisation, using weights as slopes we build more complicated tents, and using these, define generalised versions of the Takagi function. 

To this end, let $b\geqslant 2$ be an integer, $\xi\in\mathbb{C}\backslash\{0\}$ and $w:\{0,1,\ldots,b-1\}\to\mathbb{C}$ with $\sum_{k=0}^{b-1}w(k)=0$, where, to avoid the degenerate case, we suppose that $w$ is not identically zero. Denote by $T_{b,w}$, the $1$-periodic continuous piecewise linear function defined on the unit interval by $$T_{b,w}(x):= w(k)\left(x-\frac{k}{b}\right)+\frac{1}{b}\sum_{j=0}^{k-1}w(j)\quad\mbox{for}\ x\in\left[\frac{k}{b},\frac{k+1}{b}\right],$$ for each $k\in\{0,1,\ldots,b-1\}$. Since $\sum_{k=0}^{b-1} w(k)=0$, we have that $T_{b,w}(0)=T_{b,w}(1)=1$. The object of this paper, the {\em $(b,\xi,w)$-Takagi function}, denoted $\tau_{b,\xi,w}$, is defined by $$\tau_{b,\xi,w}(x):=\sum_{n\geqslant 0}\,T_{b,w}(b^nx)\left(\frac{\xi}{b}\right)^n.$$

Our paper is organised as follows. In the next section, we generalise the well-known relationship between digital sums and the Takagi function by defining deficit digit sums that take into account the complex parameter $\xi$ and the weight function $w$. In Section \ref{sec:digitstotakagi}, we proof a direct relationship between our deficit digit and our generalised Takagi functions. This relationship is used, in Section~\ref{sec:examples}, to provide explicit examples that take into account various changes in base $b$, the parameter $\xi$ and the weight function $w$. The examples are computed by exploiting a link from deficit digit sums to regular sequences, which provides a useful link to linear algebra. In Section \ref{sec:Max}, for a given integer base $b\geqslant 2$, we specify $\xi=1$ and $w(k)=b-1-2k$ (the closet generalisation to the standard Takagi function), and consider the maximal values and Fourier expansion of $\tau_{b,1,w}$. We are able to give a complete description of the maximal values and maximal level sets, which generalises results of Matrynov \cite{M1982} and Baba \cite{B1984}, among others. We end with a section containing concluding remarks and a connection to the values of Littlewood polynomials.

\section{Deficit functions and Digital Sums}\label{sec:digital}

In this section, we introduce a generalisation of Lagarias's and Maddock's deficient digit function \cite{LM2012}, which we call {\em deficit digit sums}, and construct the resulting Takagi functions.

\begin{definition} Let $b\geqslant 2$ be an integer, $\xi\in\mathbb{C}\backslash\{0\}$ and $w:\{0,1,\ldots,b-1\}\to\mathbb{C}$ with $\sum_{k=0}^{b-1}w(k)=0$. We define the {\em $(b,\xi,w)$-deficit digit function}, denoted $D_{b,\xi,w}$, for each integer $n\geqslant 0$, by \vspace{-.2cm}$$D_{b,\xi,w}(n):=\sum_{j=0}^{s-1}\xi^{s-j}w(b_j),$$ where $(n)_b=b_{s}b_{s-1}\cdots b_1b_0$ is the base-$b$ expansion of $n$.
\end{definition}

\noindent Here, we call the integer $b$ the {\em base} and $w$ the {\em weights}. The condition $\sum_{k=0}^{b-1}w(k)=0$ ensures that the weights are balanced. While the weight function $w=w_b$ depends on $b$, we suppress denoting this dependence unless necessary. For example, taking $\xi=1$ and $w(0)=-w(1)=1$, the deficit digit function is essentially the aforementioned deficient digit function of Lagarias and Maddock, which measures the difference between the numbers of $1$s and $0$s in the binary expansion of $n$, ignoring the leading digit since it's always $1$. 

\begin{lemma}\label{lem:ddf} The deficit digit function satisfies $D_{b,\xi,w}(n)=0$ for $n\in\{0,1,\ldots,b-1\}$ and $$D_{b,\xi,w}(bn+r)= D_{b,\xi,w}(n)+\xi^{\lfloor\log_bn\rfloor+1}w(r),$$ for any $n\geqslant 1$ and $0\leqslant r<b$. 
\end{lemma}

\begin{proof}
The initial values being zero immediate from the definition of $D_{b,w,\xi}$; the sums are empty, and so, zero. Now, suppose that $(n)_b=b_sb_{s-1}\cdots b_1b_0$. Then, $(bn+r)_b=c_{s+1}c_s\cdots c_1c_0$, where $c_{k+1}=b_k$ for $k\in\{0,1,\ldots,s\}$ and $c_0=r$. Using these relationships, we have \begin{multline*} D_{b,\xi,w}(bn+r)=\sum_{j=0}^s \xi^{s+1-j} w(c_j)=\sum_{j=1}^s \xi^{s+1-j} w(b_{j-1})+\xi^{s+1}w(r)\\ =\sum_{j=0}^{s-1} \xi^{s-j} w(b_j)+\xi^{s+1}w(r)=D_{b,\xi,w}(n)+\xi^{\lfloor\log_bn\rfloor+1}w(r),\end{multline*} where we have used the fact that $s=\lfloor\log_bn\rfloor$.
\end{proof}

Now, let $\mathcal{D}_{b,\xi,w}(x)$ denote the sum of the deficit digit functions of all integers up to (but not including) $x$; $$\mathcal{D}_{b,\xi,w}(x):=\sum_{0\leqslant j<\lfloor x\rfloor} D_{b,\xi,w}(j).$$ The recurrences in Lemma \ref{lem:ddf} imply a similar result for $\mathcal{D}_{b,\xi,w}(x)$.

\begin{lemma}\label{lem:sumD} The partial sums $\mathcal{D}_{b,\xi,w}(n)$ satisfy $\mathcal{D}_{b,\xi,w}(n)=0$ for $n\in\{0,1,\ldots,b-1\}$ and $$\mathcal{D}_{b,\xi,w}(bn+r)=(b-r)  \mathcal{D}_{b,\xi,w}(n)+ r\mathcal{D}_{b,\xi,w}(n+1) +\xi^{\lfloor\log_bn\rfloor+1}\sum_{j=0}^{r-1}w(j),$$ for any $n\geqslant 1$ and $0\leqslant r<b$. 
\end{lemma}

\begin{proof} The zero values at $n\in\{0,1\ldots,b-1\}$ immediately follow from those of $D_{b,\xi,w}$. For the recurrences, we consider first the value $r=0$. In this case, \begin{multline*}
\mathcal{D}_{b,\xi,w}(bn)=\sum_{0\leqslant j<bn} {D}_{b,\xi,w}(j)=\sum_{m=0}^{n-1}\sum_{k=0}^{b-1}{D}_{b,\xi,w}(bm+k)\\
=\sum_{m=1}^{n-1}\sum_{k=0}^{b-1}\left(D_{b,\xi,w}(m)+\xi^{\lfloor\log_bm\rfloor+1}w(k)\right)
=\sum_{m=1}^{n-1}\left(bD_{b,\xi,w}(m)+\xi^{\lfloor\log_bm\rfloor+1}\sum_{k=0}^{b-1}w(k)\right)\\
=b\sum_{m=1}^{n-1}D_{b,\xi,w}(m)=b \mathcal{D}_{b,\xi,w}(n),
\end{multline*} since the complete sum of the weights is zero and $D_{b,\xi,w}(0)=0$. Now, for $r\in\{0,1,\ldots,b-1\}$ and $n\geqslant 1$, we have 
\begin{align*}
\mathcal{D}_{b,\xi,w}(bn+r)&=\mathcal{D}_{b,\xi,w}(bn)+\sum_{k=0}^{r-1} {D}_{b,\xi,w}(bn+r)\\ 
&= b\mathcal{D}_{b,\xi,w}(n)+\sum_{k=0}^{r-1}\left(D_{b,\xi,w}(n)+\xi^{\lfloor\log_bn\rfloor+1}w(r)\right)\\
&=b\mathcal{D}_{b,\xi,w}(n)+rD_{b,\xi,w}(n)+\xi^{\lfloor\log_bn\rfloor+1}\sum_{k=0}^{r-1}w(r).
\end{align*} The result now follows by adding and subtracting $r\mathcal{D}_{b,\xi,w}(n)$ to and from the final equation.
\end{proof}

\begin{corollary} Let $r\in\{0,1,\ldots,b-2\}$ be the minimal integer for which $w(r)\neq 0$. Then the first nonzero value of $\mathcal{D}_{b,\xi,w}(n)$ occurs at $n=b+r+1$ and $\mathcal{D}_{b,\xi,w}(b+r+1)=\xi\cdot w(r)$.
\end{corollary}

With the deficit function and its partial sums in hand, and with inspiration taken from the relationship between deficient digit sums and the Takagi function, we continue by defining generalised digit sums and linking their partial sums to our deficit functions. To this end, for a positive integer base $b\geqslant 2$ and a nonzero complex number $\xi$, if $(n)_b=b_sb_{s-1}\cdots b_1b_0$, we define $$s_{b,\xi}(n):=\sum_{j=0}^{s}\xi^{s-j}b_j\qquad\mbox{and}\qquad\mathcal{S}_{b,\xi}(m):=\sum_{0\leqslant n<m}s_{b,\xi}(n).$$ The following proposition considers deficit functions with weights that are evenly spaced around zero---in this way, this proposition can be viewed as extending the relationship in \eqref{eq:S2} to any positive integer base. 

\begin{proposition}\label{prop:S} Let $b\geqslant 2$, $\xi\in\mathbb{C}\backslash\{0\}$ and $w(k):=b-1-2k$ for each $k\in\{0,1,\ldots,b-1\}$. For any $m\geqslant 0$, 
\vspace{-.3cm}
$$\mathcal{S}_{b,\xi}(m)=\frac{b-1}{2}\sum_{n=0}^{m-1}\sum_{j=0}^{\lfloor\log_bn\rfloor}\xi^j+\sum_{n=1}^{m-1}\big\lfloor b^{\{\log_b n\}}\big\rfloor-m\left(\frac{b-1}{2}\right)-\frac{1}{2}\mathcal{D}_{b,\xi,w}(m).$$
\end{proposition}

To prove this proposition, we use the following lemma. 

\begin{lemma}\label{lem:Xi} Let $b\geqslant 2$, $\xi\in\mathbb{C}\backslash\{0\}$ and $w(k)\in\mathbb{C}$ for each $k\in\{0,1,\ldots,b-1\}$. Further, for each $k\in\{0,1,\ldots,b-1\}$ and $n\geqslant 0$ with $(n)_b=b_sb_{s-1}\cdots b_1b_0$, set $$\Xi_k(n):=\sum_{j=0}^s \xi^{s-j}\mathbf{1}_{k}(b_j),$$ where $\mathbf{1}_k(\cdot)$ is the indicator function of $k$. The following hold.
\begin{enumerate}
\item[(i)] $\sum_{k=0}^{b-1}\Xi_k(n)=\sum_{j=0}^s\xi^{j}$.
\vspace{.1cm}
\item[(ii)] $\sum_{k=0}^{b-1}k\cdot\Xi_k(n)=s_{b,\xi}(n)$.
\vspace{.1cm}
\item[(iii)] $\sum_{k=0}^{b-1}w(k)\cdot\Xi_k(n)=D_{b,\xi,w}(n)+w(b_s)$.
\end{enumerate}
\end{lemma}

\begin{proof} Parts (i) and (ii) are near-immediate, since $$\sum_{k=0}^{b-1}\Xi_k(n)=\sum_{k=0}^{b-1}\sum_{j=0}^s \xi^{s-j}\mathbf{1}_{k}(b_j)=\sum_{j=0}^s \xi^{s-j}\sum_{k=0}^{b-1}\mathbf{1}_{k}(b_j)=\sum_{j=0}^s \xi^{s-j}=\sum_{j=0}^s \xi^{j},$$ and $$\sum_{k=0}^{b-1}k\cdot\Xi_k(n)=\sum_{k=0}^{b-1}k\sum_{j=0}^s \xi^{s-j}\mathbf{1}_{k}(b_j)=\sum_{j=0}^s \xi^{s-j}\sum_{k=0}^{b-1}k\mathbf{1}_{k}(b_j)=\sum_{j=0}^s \xi^{s-j}b_j=s_{b,\xi}(n).$$ And, similarly, we have $$\sum_{k=0}^{b-1}w(k)\cdot\Xi_k(n)=\sum_{k=0}^{b-1}w(k)\sum_{j=0}^s \xi^{s-j}\mathbf{1}_{k}(b_j)=\sum_{j=0}^s \xi^{s-j}\sum_{k=0}^{b-1}w(k)\mathbf{1}_{k}(b_j)=\sum_{j=0}^s \xi^{s-j}w(b_j),$$ which, after separating out the $j=s$ term, proves (iii).
\end{proof}

We point out that in Lemma \ref{lem:Xi}, there was no need to specify the values of the weight function $w$. In what follows, it will be important that we are using the specific weight function $w(k)=b-1-2k$.

\begin{proof}[Proof of Proposition \ref{prop:S}] Using that $w(k)=b-1-2k$, we have $$\sum_{k=0}^{b-1}w(k)\cdot\Xi_k(n)=(b-1)\sum_{k=0}^{b-1}\Xi_k(n)-2\sum_{k=0}^{b-1}k\cdot\Xi_k(n).$$ Lemma \ref{lem:Xi} then gives, for $n\geqslant 1$, that $$D_{b,\xi,w}(n)+b-1-2\big\lfloor b^{\{\log_b n\}}\big\rfloor=(b-1)\sum_{j=0}^{\lfloor\log_bn\rfloor}\xi^j-2s_{b,\xi}(n),$$ since the leading coefficient of a positive integer $n$ is $\left\lfloor {n}/{b^{\lfloor\log_b n\rfloor}}\right\rfloor=\big\lfloor b^{\{\log_b n\}}\big\rfloor$; when $n=0$, the term $\big\lfloor b^{\{\log_b n\}}\big\rfloor$ is not there.  After a small amount of rearrangement and summing over $n$ from $0$ to $m-1$, we obtain $$\mathcal{S}_{b,\xi}(m)=\frac{b-1}{2}\sum_{n=0}^{m-1}\sum_{j=0}^{\lfloor\log_bn\rfloor}\xi^j+\sum_{n=1}^{m-1}\big\lfloor b^{\{\log_b n\}}\big\rfloor-m\left(\frac{b-1}{2}\right)-\frac{1}{2}\mathcal{D}_{b,\xi,w}(m),$$ which is the desired result.
\end{proof}

As an example, let's go back to the classical case of $b=2$ and $\xi=1$ and recall that $\mathcal{S}_{2,1}(m+1)$ is equal to the function $\mathcal{S}_2(m)$ from the Introduction. Proposition \ref{prop:S} gives
\begin{align}
\nonumber\mathcal{S}_{2,1}(m)&= \frac{1}{2}\sum_{n=1}^{m-1}\left(\lfloor\log_2n\rfloor+1\right)+(m-1)-\frac{m}{2}-\frac{1}{2}\mathcal{D}_{2,1,w}(m)\\
\nonumber&=\frac{1}{2}\sum_{n=1}^{m}\lfloor\log_2n\rfloor-\frac{1}{2}\lfloor\log_2m\rfloor+m-\frac{3}{2}-\frac{1}{2}\mathcal{D}_{2,1,w}(m)\\
\nonumber&=\frac{1}{2}\left((m+1)\lfloor\log_2m\rfloor+2-2^{\lfloor\log_2m\rfloor+1}\right)-\frac{1}{2}\lfloor\log_2m\rfloor+m-\frac{3}{2}-\frac{1}{2}\mathcal{D}_{2,1,w}(m)\\
\nonumber&=\frac{m}{2}\lfloor\log_2m\rfloor-\frac{m}{2^{\{\log_2m\}}}+m-\frac{1}{2}-\frac{1}{2}\mathcal{D}_{2,1,w}(m)\\
\label{eq:S21}&=\frac{m}{2}\log_2m+m\left(1-\frac{\{\log_2m\}}{2}-\frac{1}{2^{\{\log_2m\}}}-\frac{1}{2m}\big(\mathcal{D}_{2,1,w}(m)+1\big)\right).
\end{align} Compare \eqref{eq:S21} and \eqref{eq:S2}. This comparison highlights a direct link to the Takagi function. 

\section{From Digit Deficit Functions to Generalised Takagi Functions}\label{sec:digitstotakagi}

In this section, we transition from the deficit digit functions of the previous section to our generalised Takagi functions. Recall that we are considering an integer base $b\geqslant 2$, a parameter $\xi\in\mathbb{C}\backslash\{0\}$ with $|\xi|<b$ and a weight function $w:\{0,1,\ldots,b-1\}\to\mathbb{C}$ with $\sum_{k=0}^{b-1}w(k)=0$. Our tent maps $T_{b,w}$ are defined as the $1$-periodic continuous piecewise linear function given on the unit interval by \begin{equation}\label{eq:TentMap}T_{b,w}(x):= w(k)\left(x-\frac{k}{b}\right)+\frac{1}{b}\sum_{j=0}^{k-1}w(j)\quad\mbox{for}\ x\in\left[\frac{k}{b},\frac{k+1}{b}\right],\end{equation} for each $k\in\{0,1,\ldots,b-1\}$ and our generalised {\em $(b,\xi,w)$-Takagi function}, denoted $\tau_{b,\xi,w}$, is defined by $$\tau_{b,\xi,w}(x):=\sum_{n\geqslant 0}\,T_{b,w}(b^nx)\left(\frac{\xi}{b}\right)^n.$$
In addition to collecting several properties of this function, the main purpose of this section is to provide an explicit relationship between these generalised Takagi functions and the partial sums of deficit digit functions.

Note that since $|\xi|<b$ and $T_{b,w}$ is bounded, $\tau_{b,\xi,w}$ is continuous. In fact, $\tau_{b,\xi,w}$ is the uniform limit of its partial sums $\tau_{b,\xi,w}^m(x):=\sum_{n=0}^mT_{b,w}(b^nx)({\xi}/{b})^n$, which are themselves piecewise continuous linear functions. One can immediately see this since for each $n\geqslant 0$, the function $T_{b,w}(b^nx)$ is linear on the interval $\left[\frac{k}{b^{\ell+1}},\frac{k+1}{b^{\ell+1}}\right]$ for any integer $k$ and all $\ell\geqslant n$. As well, the values of the partial sums of $\tau_{b,\xi,w}^m$ at $b$-adic rationals stabilise. Indeed, for any rational $k/b^m$, we have that $T_{b,w}(b^n k/b^m)=0$ for $n\geqslant m$, since the argument is then an integer. We record these observations as the following lemma.

\begin{lemma}\label{lem:taum} Let $b\geqslant 2$ be an integer, $\xi\in\mathbb{C}\backslash\{0\}$ with $|\xi|<b$ and $w:\{0,1,\ldots,b-1\}\to\mathbb{C}$ with $\sum_{k=0}^{b-1}w(k)=0$. The following hold.
\begin{enumerate}
\item[(i)] For each $j,m\geqslant 0$, $\tau_{b,\xi,w}\big(\frac{j}{b^m}\big)=\tau_{b,\xi,w}^{m-1}\big(\frac{j}{b^m}\big)$.
\item[(ii)] For each integer $j$, the function $\tau_{b,\xi,w}^{m}$ is linear on the interval $\left[\frac{j}{b^{m+1}},\frac{j+1}{b^{m+1}}\right]$.
\item[(iii)] The sequence $\tau_{b,\xi,w}^{m}$ converges uniformly to $\tau_{b,\xi,w}$.
\end{enumerate}
\end{lemma}

We now arrive at the main result of this section, which relates the deficit digit sums to our generalised Takagi function.

\begin{proposition}\label{prop:xiDtau} Let $b\geqslant 2$ be an integer, $\xi\in\mathbb{C}\backslash\{0\}$ with $|\xi|<b$ and $w:\{0,1,\ldots,b-1\}\to\mathbb{C}$ with $\sum_{k=0}^{b-1}w(k)=0$. Then, for any positive integer $n$, $$\mathcal{D}_{b,\xi,w}(n)=\xi  b^{\lfloor \log_b n\rfloor} \tau_{b,\xi,w}\hspace{-.1cm}\left(\frac{n}{b^{\lfloor\log_b n\rfloor}}\right).$$
\end{proposition}

\begin{proof} Since $\lfloor\log_b(k)\rfloor=0$ for any $k\in\{1,\ldots,b-1\}$, $\tau_{b,\xi,w}(n)=0$ for any integer $n$ and $\mathcal{D}_{b,\xi,w}(n)=0$ for each $n\in\{0,1,\ldots,b-1\}$, the result holds for each $n\in\{0,1,\ldots,b-1\}$. Thus it is enough to show that the function $$\mathcal{T}_{b,\xi,w}(n):=\xi  b^{\lfloor \log_b n\rfloor} \tau_{b,\xi,w}\hspace{-.1cm}\left(\frac{n}{b^{\lfloor\log_b n\rfloor}}\right)$$ satisfies the same recurrences as $\mathcal{D}_{b,\xi,w}(n)$ (see Lemma \ref{lem:sumD}). Note that $$ \mathcal{T}_{b,\xi,w}(bn)=\xi  b^{\lfloor \log_b bn\rfloor} \tau_{b,\xi,w}\hspace{-.1cm}\left(\frac{bn}{b^{\lfloor\log_b bn\rfloor}}\right)=b \cdot\xi  b^{\lfloor \log_b n\rfloor} \tau_{b,\xi,w}\hspace{-.1cm}\left(\frac{n}{b^{\lfloor\log_b n\rfloor}}\right)=b\cdot \mathcal{T}_{b,\xi,w}(n),$$ since $\lfloor \log_b bn\rfloor=1+\lfloor \log_b n\rfloor$. In our consideration of $\mathcal{T}_{b,\xi,w}(bn+r)$ for $r\in\{1,\ldots,b-1\}$, we will separate out two cases, which correspond to whether or not $\lfloor \log_b n\rfloor=\lfloor \log_b (n+1)\rfloor$. In each of these two cases, we must know the values of $\mathcal{T}_{b,\xi,w}(bn+r)$, $\mathcal{T}_{b,\xi,w}(n)$ and $\mathcal{T}_{b,\xi,w}(n+1)$.

To this end, suppose that $\lfloor \log_b n\rfloor=\lfloor \log_b (n+1)\rfloor$, so that $n\neq b^m-1$ for any positive integer $m$. Then
\begin{align}\nonumber \mathcal{T}_{b,\xi,w}(bn+r)&= \xi  b^{\lfloor \log_b (bn+r)\rfloor} \tau_{b,\xi,w}\hspace{-.1cm}\left(\frac{bn+r}{b^{\lfloor\log_b bn+r\rfloor}}\right)=\xi  b^{\lfloor \log_b n\rfloor+1} \tau_{b,\xi,w}^{\lfloor\log_b n\rfloor}\hspace{-.1cm}\left(\frac{bn+r}{b^{\lfloor\log_b n\rfloor+1}}\right)\\
\nonumber&=\xi  b^{\lfloor \log_b n\rfloor+1} \tau_{b,\xi,w}^{\lfloor\log_b n\rfloor-1}\hspace{-.1cm}\left(\frac{bn+r}{b^{\lfloor\log_b n\rfloor+1}}\right)+\xi^{\lfloor \log_b n\rfloor+1}b\, T_{b,w}\hspace{-.1cm}\left(\frac{bn+r}{b}\right)\\
\nonumber&=\xi  b^{\lfloor \log_b n\rfloor+1} \tau_{b,\xi,w}^{\lfloor\log_b n\rfloor-1}\hspace{-.1cm}\left(\frac{bn+r}{b^{\lfloor\log_b n\rfloor+1}}\right)+\xi^{\lfloor \log_b n\rfloor+1}b\, T_{b,w}\hspace{-.1cm}\left(\frac{r}{b}\right)\\
\label{eq:Tbnr,eq}&=\xi  b^{\lfloor \log_b n\rfloor+1} \tau_{b,\xi,w}^{\lfloor\log_b n\rfloor-1}\hspace{-.1cm}\left(\frac{bn+r}{b^{\lfloor\log_b n\rfloor+1}}\right)+\xi^{\lfloor \log_b n\rfloor+1}\sum_{j=0}^{r-1}w(j),
\end{align} where we have used both Lemma \ref{lem:taum} and the definition of $T_{\xi,w}$. Thus, using \eqref{eq:Tbnr,eq}, Lemma \ref{lem:taum} and the relevant definitions, and also recalling that we are assuming $\lfloor \log_b n\rfloor=\lfloor \log_b (n+1)\rfloor$, we have 
\begin{align}
\nonumber\mathcal{T}_{b,\xi,w}(bn+r)&-(b-r)  \mathcal{T}_{b,\xi,w}(n)- r\mathcal{T}_{b,\xi,w}(n+1) -\xi^{\lfloor\log_bn\rfloor+1}\sum_{j=0}^{r-1}w(j)\\
\nonumber&=\xi  b^{\lfloor \log_b n\rfloor+1} \tau_{b,\xi,w}^{\lfloor\log_b n\rfloor-1}\hspace{-.1cm}\left(\frac{bn+r}{b^{\lfloor\log_b n\rfloor+1}}\right)-(b-r)\xi  b^{\lfloor \log_b n\rfloor} \tau_{b,\xi,w}^{\lfloor\log_b n\rfloor-1}\hspace{-.1cm}\left(\frac{n}{b^{\lfloor\log_b n\rfloor}}\right)\\
\nonumber&\qquad\qquad\qquad\qquad-r\xi b^{\lfloor \log_b n\rfloor} \tau_{b,\xi,w}^{\lfloor\log_b n\rfloor-1}\hspace{-.1cm}\left(\frac{n+1}{b^{\lfloor\log_b n\rfloor}}\right)\\
\label{eq:T3diffeq}&=\xi  b^{\lfloor \log_b n\rfloor}\left(b\,\tau_{b,\xi,w}^{\lfloor\log_b n\rfloor-1}\hspace{-.1cm}\left(\frac{bn+r}{b^{\lfloor\log_b n\rfloor+1}}\right)-(b-r)\tau_{b,\xi,w}^{\lfloor\log_b n\rfloor-1}\hspace{-.1cm}\left(\frac{n}{b^{\lfloor\log_b n\rfloor}}\right)\right.\\
\nonumber&\qquad\qquad\qquad\qquad\left.-r\tau_{b,\xi,w}^{\lfloor\log_b n\rfloor-1}\hspace{-.1cm}\left(\frac{n+1}{b^{\lfloor\log_b n\rfloor}}\right)\right).
\end{align} But, the function $\tau_{b,\xi,w}$ is a linear function on $[n/b^{\lfloor\log_b n\rfloor},(n+1)/b^{\lfloor\log_b n\rfloor}]$. A quick calculation then shows that $$(b-r)\tau_{b,\xi,w}^{\lfloor\log_b n\rfloor-1}\hspace{-.1cm}\left(\frac{n}{b^{\lfloor\log_b n\rfloor}}\right)+r\tau_{b,\xi,w}^{\lfloor\log_b n\rfloor-1}\hspace{-.1cm}\left(\frac{n+1}{b^{\lfloor\log_b n\rfloor}}\right)=b\,\tau_{b,\xi,w}^{\lfloor\log_b n\rfloor-1}\hspace{-.1cm}\left(\frac{bn+r}{b^{\lfloor\log_b n\rfloor+1}}\right),$$ which means that the right-hand side of \eqref{eq:T3diffeq} is equal to zero, and so $\mathcal{T}_{b,\xi,w}(n)$ satisfies the recurrence in Lemma \ref{lem:sumD} for those $n$ with $\lfloor \log_b n\rfloor=\lfloor \log_b (n+1)\rfloor$.

Finally, assume $\lfloor \log_b n\rfloor\neq\lfloor \log_b (n+1)\rfloor$, so $n=b^m-1$ for some positive integer $m$. Then, using the same steps as above, but omitting the details, we have
\begin{equation}\label{eq:Tbnr,neq} \mathcal{T}_{b,\xi,w}(bn+r)= \xi  b^{m} \tau_{b,\xi,w}\hspace{-.1cm}\left(\frac{b^{m+1}-b+r}{b^{m}}\right)
=\xi  b^{m} \tau_{b,\xi,w}^{m-2}\hspace{-.1cm}\left(\frac{r-b}{b^{m}}\right)+\xi^{m}\sum_{j=0}^{r-1}w(j).
\end{equation} As above, but now with $n=b^m-1$, so that $\lfloor \log_b n\rfloor=m-1$ and $\mathcal{T}_{b,\xi,w}(b^m)=0$, we have  
\begin{multline}
\label{eq:T3diffneq}\mathcal{T}_{b,\xi,w}(bn+r)-(b-r)  \mathcal{T}_{b,\xi,w}(n)- r\mathcal{T}_{b,\xi,w}(n+1) -\xi^{\lfloor\log_bn\rfloor+1}\sum_{j=0}^{r-1}w(j)\\ =\xi  b^{m} \tau_{b,\xi,w}^{m-2}\hspace{-.1cm}\left(\frac{r-b}{b^{m}}\right)-(b-r)\xi  b^{m-1} \tau_{b,\xi,w}^{m-2}\hspace{-.1cm}\left(\frac{-1}{b^{m-1}}\right).
\end{multline} Now, notice that $\frac{- 1}{b^{m-1}}$ and $\frac{r-b}{b^m}$ both lie in the interval $\left[\frac{-1}{b^{m-1}}, 0\right]$. Since $\tau_{b,\xi,w}^{m-2}$ is a linear function on this interval and $\tau_{b,\xi,w}^{m-2}(0) =0$, there is a linear transformation $L:\mathbb{R}\rightarrow \mathbb{R}$, which agrees with $\tau_{b,\xi,w}^{m-2}$ on the interval $\left[\frac{-1}{b^{m-1}},0\right]$. Then, continuing \eqref{eq:T3diffneq}, we have that 
$$\xi  b^{m} \tau_{b,\xi,w}^{m-2}\hspace{-.1cm}\left(\frac{r-b}{b^{m}}\right)-(b-r)\xi  b^{m-1} \tau_{b,\xi,w}^{m-2}\hspace{-.1cm}\left(\frac{-1}{b^{m-1}}\right)=\xi L({r-b})-\xi L({r-b})=0.$$ 

Thus, for all $n$, $\mathcal{T}_{b,\xi,w}(n)$ satisfies the same recurrences as $\mathcal{D}_{b,\xi,w}(n)$. Since their initial values are also equal, we have $\mathcal{T}_{b,\xi,w}(n)=\mathcal{D}_{b,\xi,w}(n)$, which finishes the proof of the proposition.
\end{proof}

As we end this section, note that the recurrences in Lemmas \ref{lem:ddf} and \ref{lem:sumD} combined with Proposition \ref{prop:xiDtau} can be used to construct an iterated function systems whose attractors are the generalised Takagi functions. Such iterated function systems can also be described by two-scale difference equations; see Daubechies and Lagarias \cite{DL1991} for details. In the next section, we use the basis of these ideas to compute several examples.

\section{Explicit examples}\label{sec:examples}

For a given base $b\geqslant 2$, $\xi\in\mathbb{C}\backslash\{0\}$ and the weight function $w(k)=b-1-2k$, the recurrences in Lemma~\ref{lem:ddf} imply, for the the matrices ${\bf A}_0,{\bf A}_1,\ldots,{\bf A}_{b-1}$ with $${\bf A}_k:=\begin{pmatrix} 1 & w(k)\\ 0 & \xi\end{pmatrix}$$ for $k\in\{0,1,\ldots, b-1\}$, that the value of the $(b,\xi,w)$-digit deficit function ${D}_{b,\xi,w}(n)$ is given by $${D}_{b,\xi,w}(n)={\bf e}_1^T {\bf A}_{b_0}{\bf A}_{b_1}\cdots {\bf A}_{b_{s-1}}(0\ \xi)^T,$$ where $(n)_b=b_sb_{s-1}\cdots b_1b_0$, and ${\bf e}_1$ is the first standard $2\times 1$ elementary column vector. 

This `linear representation' is very close to falling within the definition of a $b$-regular sequence---a generalisation of sequences arising from deterministic finite automata; for details and historical developments, see Allouche and Shallit \cite{AS1992, ASbook}. The problem here is that the value of ${D}_{b,\xi,w}(n)$ does not depend on the leading base-$b$ digit, a conscious decision on our part, since the leading digit does not have the full choice of values from $\{0,1,\ldots, b-1\}$. It can never equal $0$. What is interesting to us is that the summatory function $\mathcal{D}_{b,\xi,w}(n)$ is provably a regular sequence, which implies that $D_{b,\xi,w}(n)$ is as well. 

In general, for a base $b\geqslant 2$, a sequence $f$ is {\em $b$-regular} (commonly called {\em regular} when the $b$ is understood), if the set $\mathcal{K}_{b}(f):=\{(f(b^\ell n+r))_{n\geqslant 0}:\ell\geqslant 0, 0\leqslant r<b^\ell\}$ lies in a finitely generated $\mathbb{C}$-vector space, say with dimension $d$. The finite relationships between the members of $\mathcal{K}_{b}(f)$ then imply that there are vectors ${\bf u},{\bf v}\in\mathbb{C}^{d\times 1}$ and matrices ${\bf M}_0,{\bf M}_1,\ldots,{\bf M}_{b-1}\in\mathbb{C}^{d\times d}$ such that $f(n)={\bf u}^T {\bf M}_{b_0}{\bf M}_{b_1}\cdots {\bf M}_{b_{s-1}}{\bf M}_{b_{s}}{\bf v},$ where $(n)_b=b_sb_{s-1}\cdots b_1b_0$. 

In our context, Lemma \ref{lem:sumD} implies the following result. 

\begin{proposition}\label{prop:Disbreg} Let $b\geqslant 2$ be an integer, $\xi\in\mathbb{C}\backslash\{0\}$ with $|\xi|<b$ and $w:\{0,1,\ldots,b-1\}\to\mathbb{C}$ with $\sum_{k=0}^{b-1}w(k)=0$. Then, for any positive integer $n$, $$\mathcal{D}_{b,\xi,w}(n)={\bf e}_1^T{\bf D}_{b_0}{\bf D}_{b_1}\cdots{\bf D}_{b_{s-1}}{\bf D}_{b_s} (0\ 0\ \xi)^T,$$ where $(n)_b=b_sb_{s-1}\cdots b_1b_0$, ${\bf e}_1$ is the first standard $3\times 1$ elementary column vector and, for each $r\in\{0,1,\ldots,b-1\}$, $${\bf D}_r:=\begin{pmatrix} b-r & r & \sum_{k=0}^{r-1}w(k)\\ b-r-1 & r+1 & \sum_{k=0}^{r}w(k)\\ 0&0&\xi.\end{pmatrix}$$ In particular, the sequence of values of $\mathcal{D}_{b,\xi,w}(n)$ is $b$-regular. 
\end{proposition}

\begin{proof} The recurrences of Lemma \ref{lem:sumD} show that $\mathcal{K}_b(\mathcal{D}_{b,\xi,w})$ is contained in the $3$-dimensional complex vector space $V$ spanned by the sequences $(\mathcal{D}_{b,\xi,w}(n))_{n\geqslant 1}$, $(\mathcal{D}_{b,\xi,w}(n+1))_{n\geqslant 1}$ and $(\xi^{\lfloor\log_b n\rfloor}+1)_{n\geqslant 1}$. The matrices ${\bf D}_r$ capture the specific recurrences; in particular, setting $${\bf w}(n):=\big(\mathcal{D}_{b,\xi,w}(n) \ \ \mathcal{D}_{b,\xi,w}(n+1) \ \ \xi^{\lfloor\log_bn\rfloor+1}\big)^T,$$ we have that ${\bf w}(bn+r)={\bf D}_r\cdot{\bf w}(n)$, for each $n\geqslant 1$ and $r\in\{0,1,\ldots,b-1\}$. Using this relationship, for $(n)_b=b_sb_{s-1}\cdots b_1b_0$, we have \begin{align*}\mathcal{D}_{b,\xi,w}(n)&={\bf e}_1^T{\bf w}(b_sb^s+b_{s-1}b^{s-1}+\cdots +b_1b+b_0)\\ 
&={\bf e}_1^T{\bf D}_{b_0}{\bf w}(b_sb^{s-1}+b_{s-1}b^{s-2}+\cdots+b_1)\\
&={\bf e}_1^T{\bf D}_{b_0}{\bf D}_{b_1}{\bf w}(b_sb^{s-2}+b_{s-1}b^{s-3}+\cdots+b_2)\\
&={\bf e}_1^T{\bf D}_{b_0}{\bf D}_{b_1}\cdots{\bf D}_{b_{s-1}}{\bf D}_{b_s}{\bf w}(0),
\end{align*} which, noting that ${\bf w}(0)=(0\ 0\ \xi)^T$, finishes the proof.
\end{proof}

The combination of Proposition \ref{prop:xiDtau} and Proposition \ref{prop:Disbreg} allow us to easily compute various examples of the generalised Takagi functions $\tau_{b,\xi,w}$. 

\begin{figure}[h]
\begin{center}
\begin{subfigure}{0.315\textwidth}
  \includegraphics[width=\linewidth]{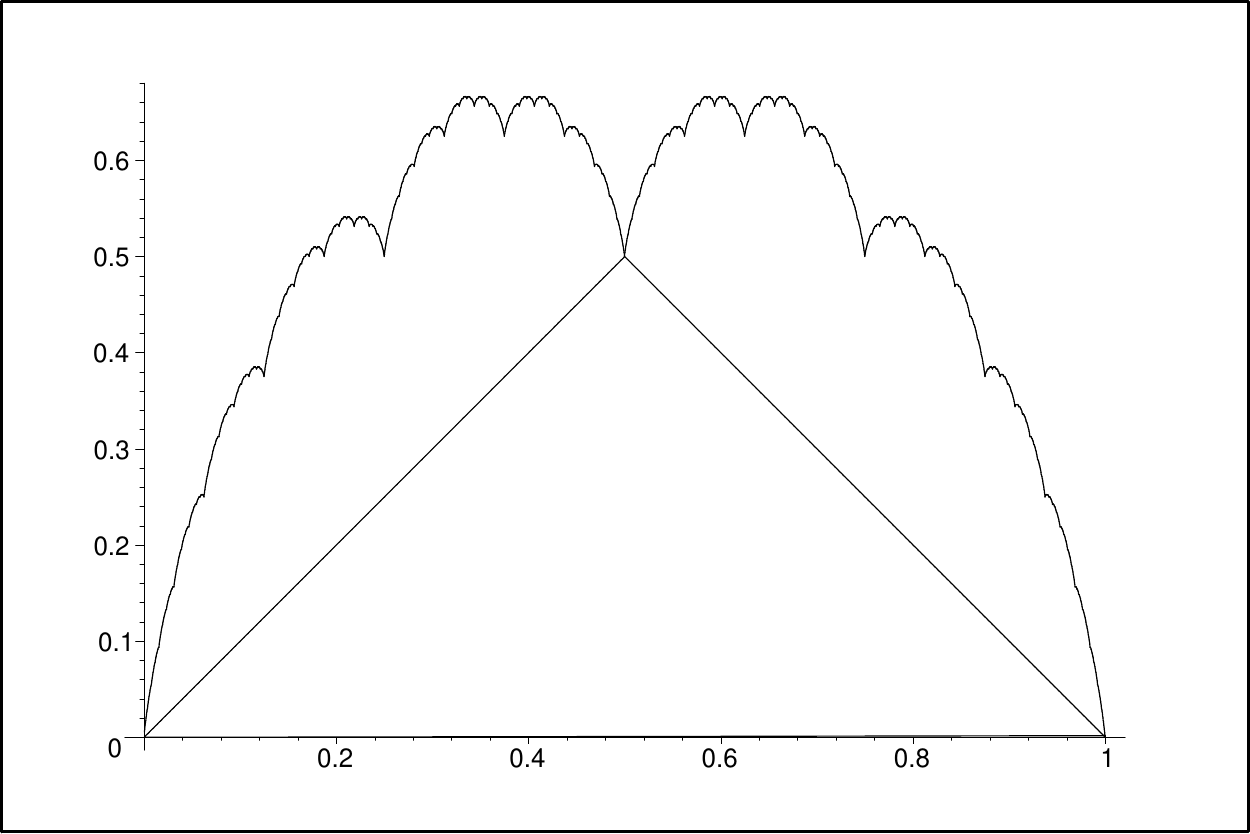}
  \includegraphics[width=\linewidth]{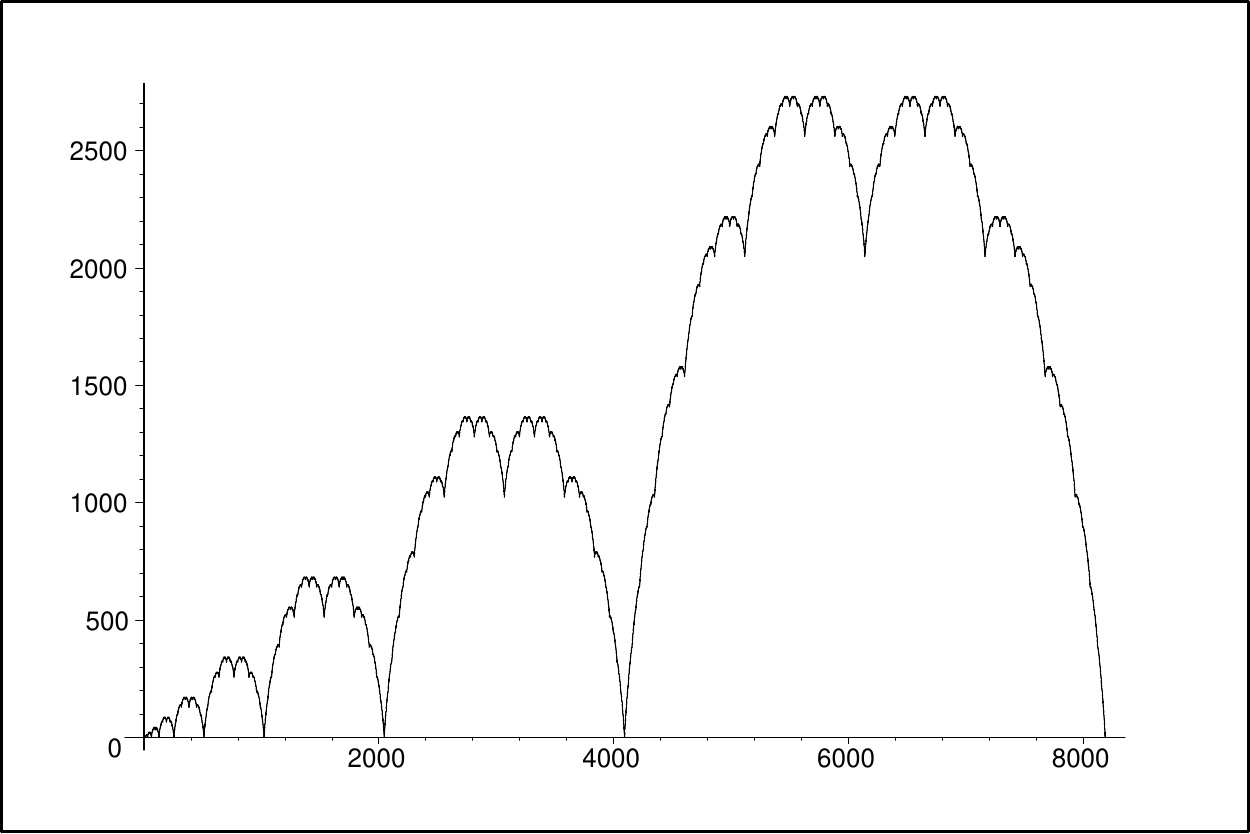}
  \caption{Base $b=2$}
\end{subfigure}
\begin{subfigure}{0.315\textwidth}
  \includegraphics[width=\linewidth]{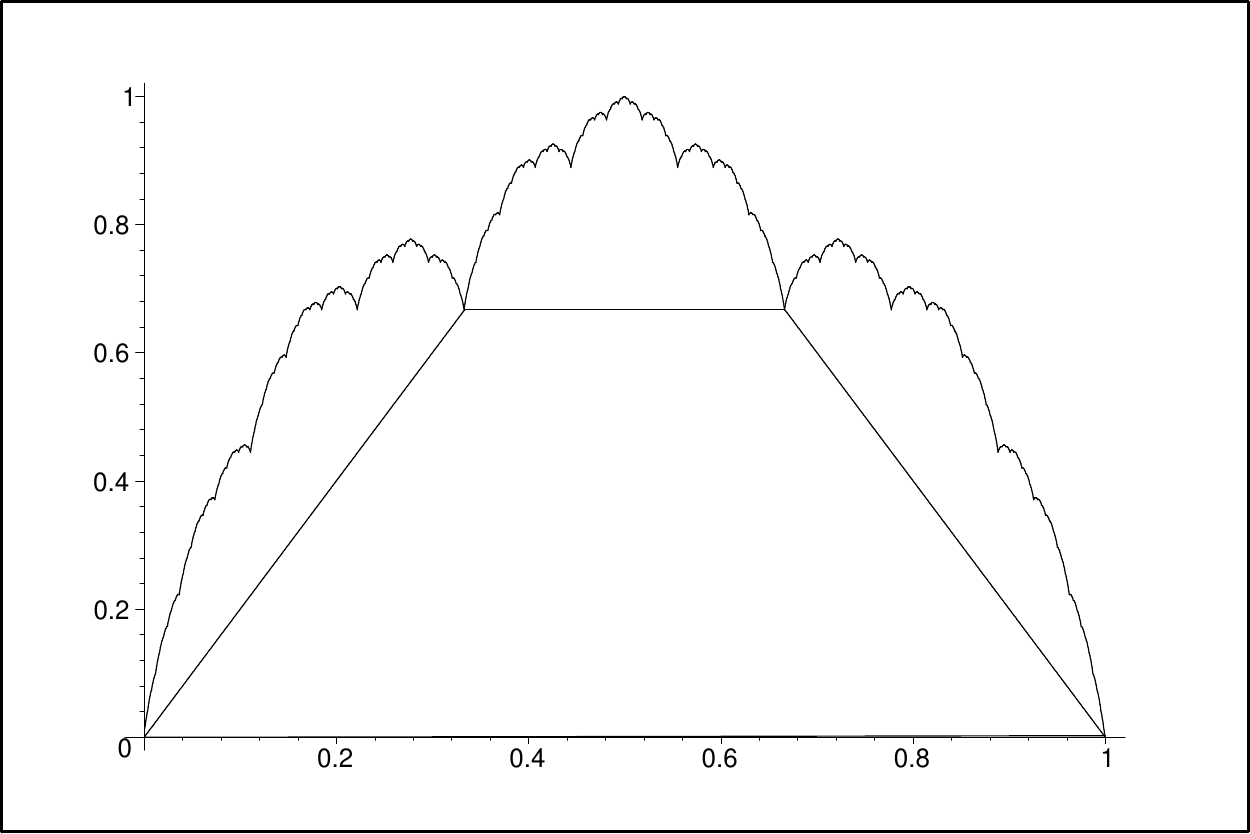}
  \includegraphics[width=\linewidth]{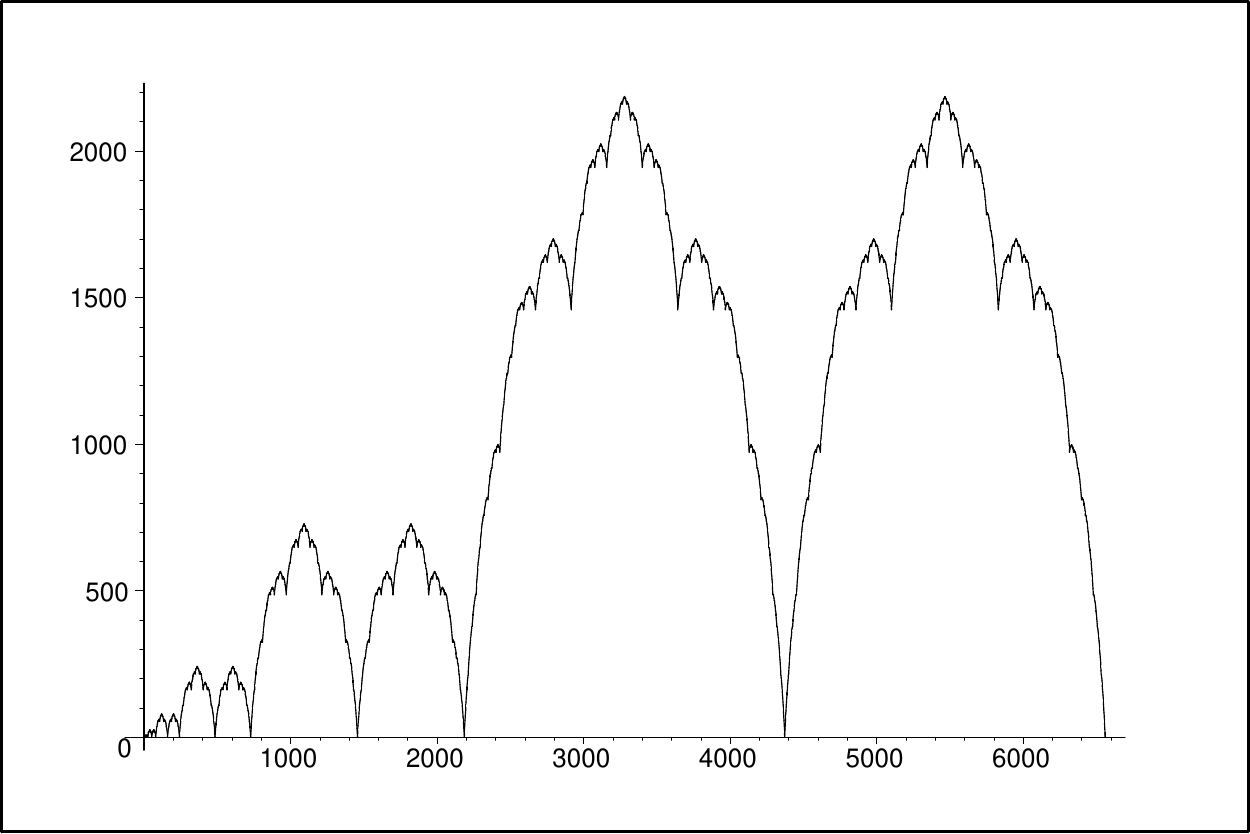}
  \caption{Base $b=3$}
\end{subfigure}
\begin{subfigure}{0.315\textwidth}
  \includegraphics[width=\linewidth]{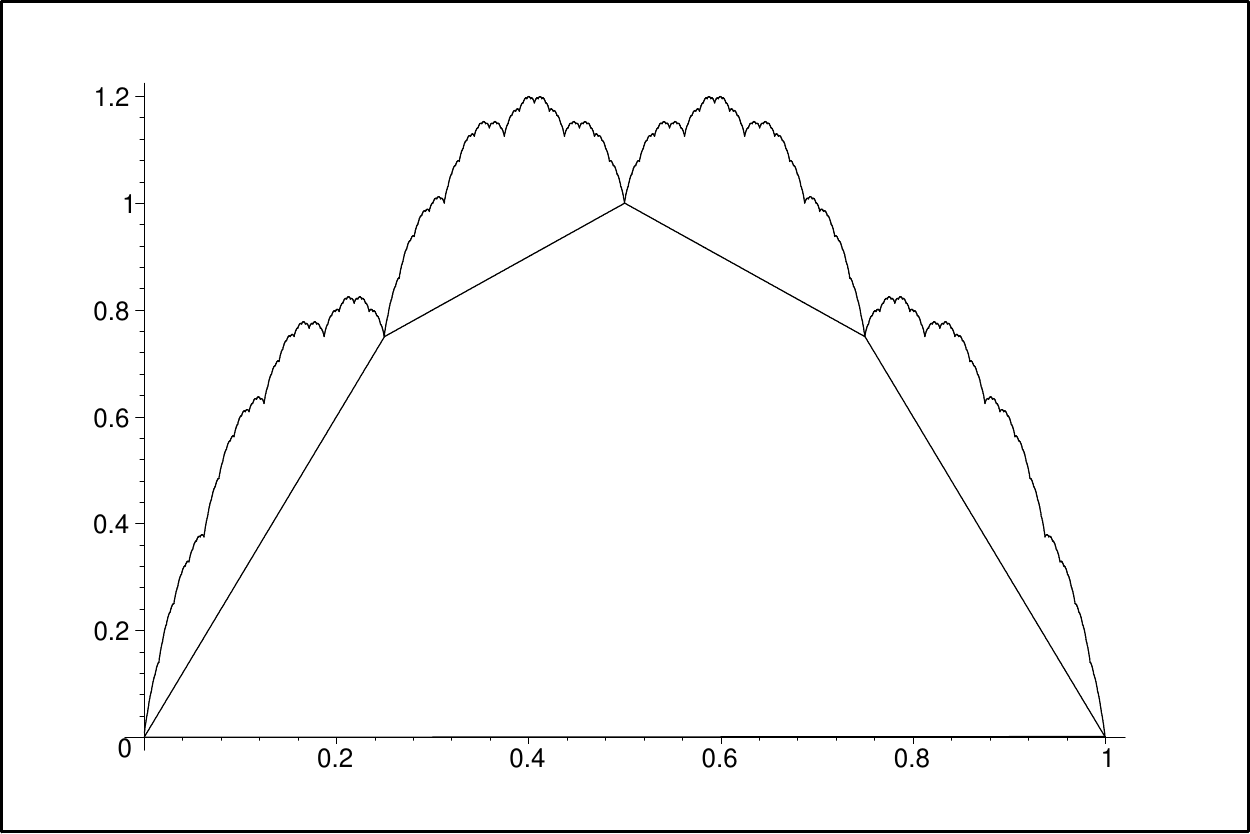}
  \includegraphics[width=\linewidth]{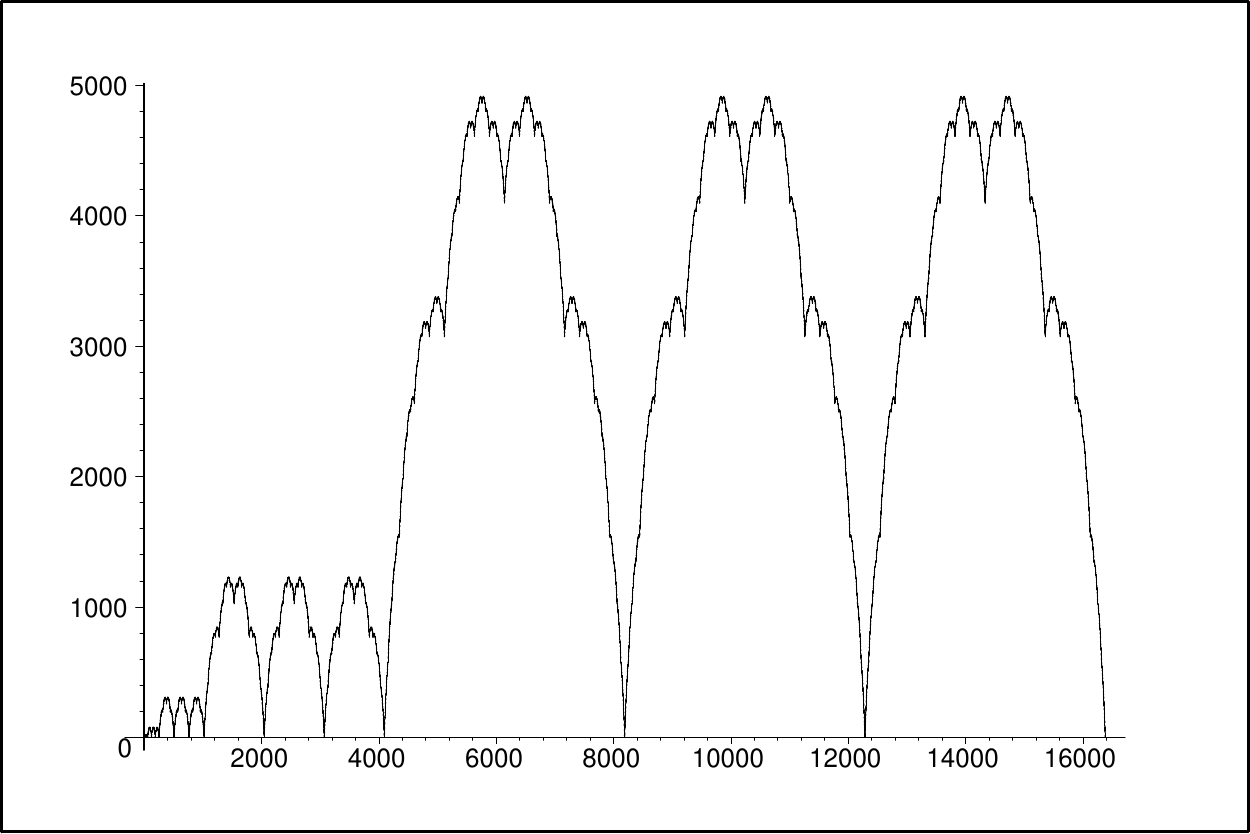}
  \caption{Base $b=4$}
\end{subfigure}
\end{center}
\caption{{\small Takagi functions $\tau_{b,1,w}$ plotted with their tent maps $T_{b,w}$ (top row) and deficit digit sums $\mathcal{D}_{b,1,w}(n)$ (bottom row) with weight function $w(k)=b-1-2k$ for each of the bases $b=2,3,4$. The graphs of $\mathcal{D}_{b,1,w}(n)$ are taken out to $n=2^{13}$, $n=3^8$ and $n=4^7$, for bases $b=2,3$ and $4$, respectively.}}
\label{Fig:tauxi=1}
\end{figure}

We begin by considering the plots of generalised Takagi functions $\tau_{b,\xi,w}$ for different bases $b$, each with $\xi=1$ and the standard weight function $w(k)=b-1-2k$ for $k\in\{0,1,\ldots,b-1\}$; see Figure \ref{Fig:tauxi=1}. In particular, Figure \ref{Fig:tauxi=1}(A) contains the original Takagi function (top) with its tent function and its related digit deficit sum (bottom). Note that the deficit digits sums have repeating bumps ($b-1$ times)---this is due to the fact that we (purposely) suppressed the contributions of leading digits.

The question of limiting behaviour with increasing the bases arises immediately, and indeed, in general, we get the following result. 

\begin{proposition}\label{prop:limit} Let $b\geqslant 2$ be an integer and for each $b$ let $w_b:\{0,1,\ldots,b-1\}\to\mathbb{C}$ with $\sum_{k=0}^{b-1}w_b(k)=0$. If $\lim_{b\to\infty}T_{b,w_b}(x)$ exists, then $$\lim_{b\to\infty} \tau_{b,1,w_b}(x)=\lim_{b\to\infty}T_{b,w_b}(x).$$
\end{proposition} 

\begin{proof} Let $x\in\mathbb{R}$ be arbitrary but fixed, and consider $\tau_{b,1,w_b}^m(x)$ as a sequence over both $b$ and $m$. By Lemma \ref{lem:taum}(iii), the convergence as $m\to\infty$ to $\tau_{b,1,w_b}(x)$ is uniform. As well, $$\lim_{b\to\infty}\tau_{b,1,w_b}^m(x)=\lim_{b\to\infty} \sum_{n=0}^m \frac{T_{b,w_b}(b^nx)}{b^n}=\lim_{b\to\infty}T_{b,w_b}(x)+\lim_{b\to\infty}\frac{1}{b}\sum_{n=1}^m \frac{T_{b,w_b}(b^nx)}{b^{n-1}}=\lim_{b\to\infty}T_{b,w_b}(x),$$ since $T_{b,w_b}(x)$ is bounded. Thus, by the Moore-Osgood Theorem, the limits over $b$ and $m$ can be switched, and  the result follows.
\end{proof}

As a consequence of Proposition \ref{prop:limit}, if we use the weights to fix the maximal height of the standard tent maps to be equal to one, as the base grows, we have the following.

\begin{proposition} Let $x\in[0,1]$, $\xi=1$ and for any base $b\geqslant 2$, let $$w_b(k)= \frac{b-1-2k}{\left\lfloor\frac{b}{2}\right\rfloor\left(1-\frac{1}{b}\left\lfloor\frac{b}{2}\right\rfloor\right)},$$ for $k\in\{0,1,\ldots,b-1\}$. Then $\lim_{b\to\infty} \tau_{b,1,w_b}(x)=4x(1-x).$
\end{proposition}

\begin{proof} We have that maximum of $\sum_{k=0}^j(b-1-2k)$ occurs when $j=\left\lfloor\frac{b}{2}\right\rfloor$, and there, this sum is equal to $\left\lfloor\frac{b}{2}\right\rfloor\left(1-\frac{1}{b}\left\lfloor\frac{b}{2}\right\rfloor\right)$. Thus the maximum value of each $T_{b,w_b}(x)$ is equal to one. Thus, by Proposition \ref{prop:limit}, to prove the result, it is enough to show that the limit of $T_{b,w_b}(x)$ as $b\to\infty$ exists and is equal to $4x(1-x)$. We do this using an elementary triangle inequality approach. 

To this end, let $x\in[0,1]$ be fixed and $\varepsilon>0$ be given. For each $b$, let $q_b=k_b/b$ be the $b$-adic rational closest to $x$. Then $$T_{b,w_b}(q_b)=\sum_{j=0}^{k_b-1}\frac{w_b(j)}{b}=\frac{\sum_{j=0}^{k_b-1}(b-1-2k)}{b\left\lfloor\frac{b}{2}\right\rfloor\left(1-\frac{1}{b}\left\lfloor\frac{b}{2}\right\rfloor\right)}=\frac{b\left(\frac{k_b}{b}\right)\left(1-\frac{k_b}{b}\right)}{\left\lfloor\frac{b}{2}\right\rfloor\left(1-\frac{1}{b}\left\lfloor\frac{b}{2}\right\rfloor\right)}=\frac{b\cdot q_b(1-q_b)}{\left\lfloor\frac{b}{2}\right\rfloor\left(1-\frac{1}{b}\left\lfloor\frac{b}{2}\right\rfloor\right)}.$$ Now, since $\frac{b}{\left\lfloor\frac{b}{2}\right\rfloor\left(1-\frac{1}{b}\left\lfloor\frac{b}{2}\right\rfloor\right)}\to 4$ as $b\to\infty$, and $4x(1-x)$ is uniformly continuous on $[0,1]$, given any $\varepsilon>0$, there is a $B:=B(\varepsilon)>0$, such that for $b>B$, both $$|x-q_b|<\frac{\varepsilon}{8}\quad\mbox{and}\quad\big|T_{b,w_b}(q_b)-4x(1-x)\big|<\frac{\varepsilon}{2}.$$
Also, for each $b$, the largest absolute value of the slopes of the continuous piecewise linear function $T_{b,w_b}(x)$ is $|w_b(0)|$. As a sequence in $b$, $|w_b(0)|$ is increasing and $\lim_{b\to\infty}|w_b(0)|=4$. Thus each $T_{b,w_b}(x)$ is a Lipschitz continuous function with Lipschitz constant at most $4$. Collecting the above, we have that \begin{equation*}\big|T_{b,w_b}(x)-4x(1-x)\big|\leqslant \big|T_{b,w_b}(x)-T_{b,w_b}(q_b)\big|+\big|T_{b,w_b}(q_b)-4x(1-x)\big|<\frac{4\varepsilon}{8}+\frac{\varepsilon}{2}=\varepsilon.\qedhere\end{equation*}
\end{proof}

\begin{remark} It worth comparing the result of the above proposition with the well-known result that using the standard weightings $w(0))=-w(1)=2$, we have $\tau_{2,1/2,w}(x)=4x(1-x)$.
\end{remark}

\begin{figure}[h]
\begin{center}
\includegraphics[width=0.33\linewidth]{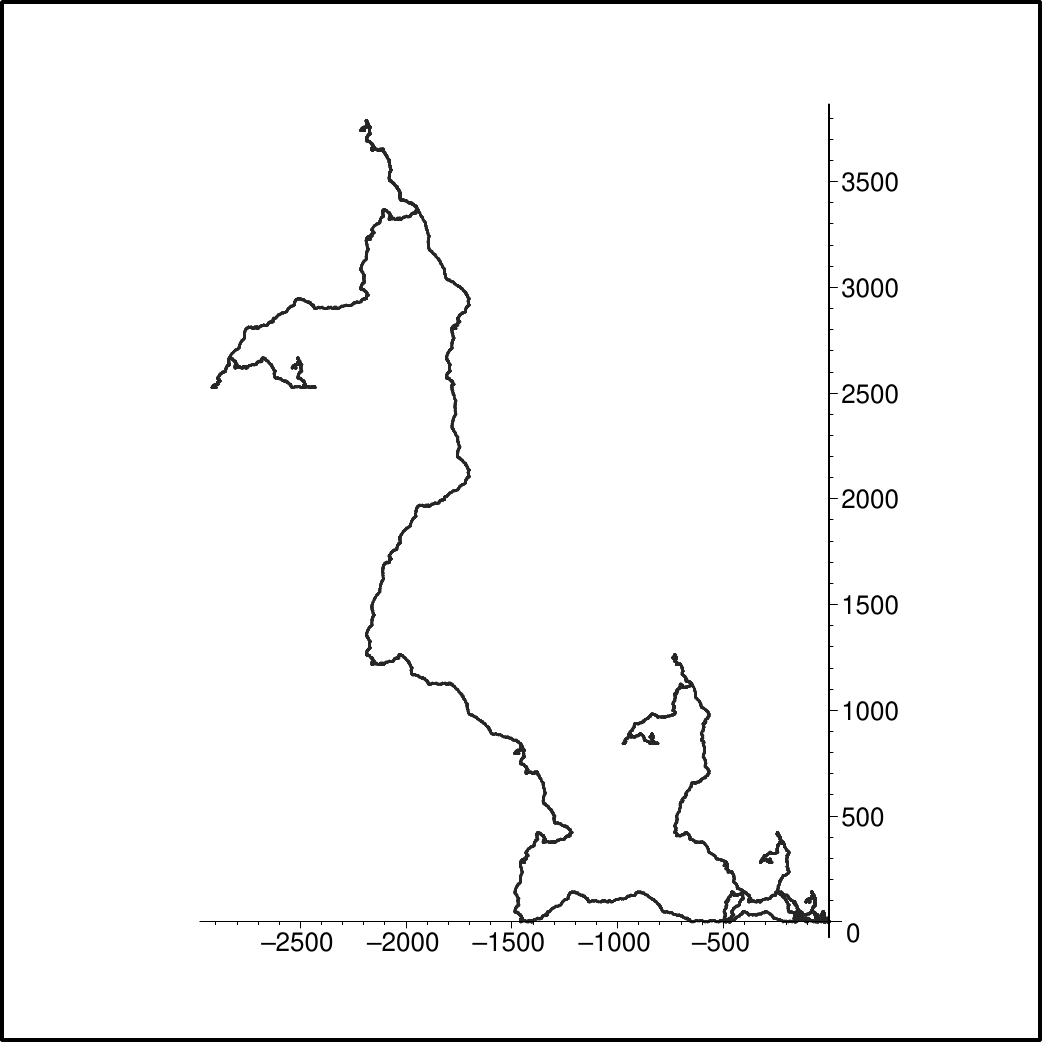}  
\includegraphics[width=0.66\linewidth]{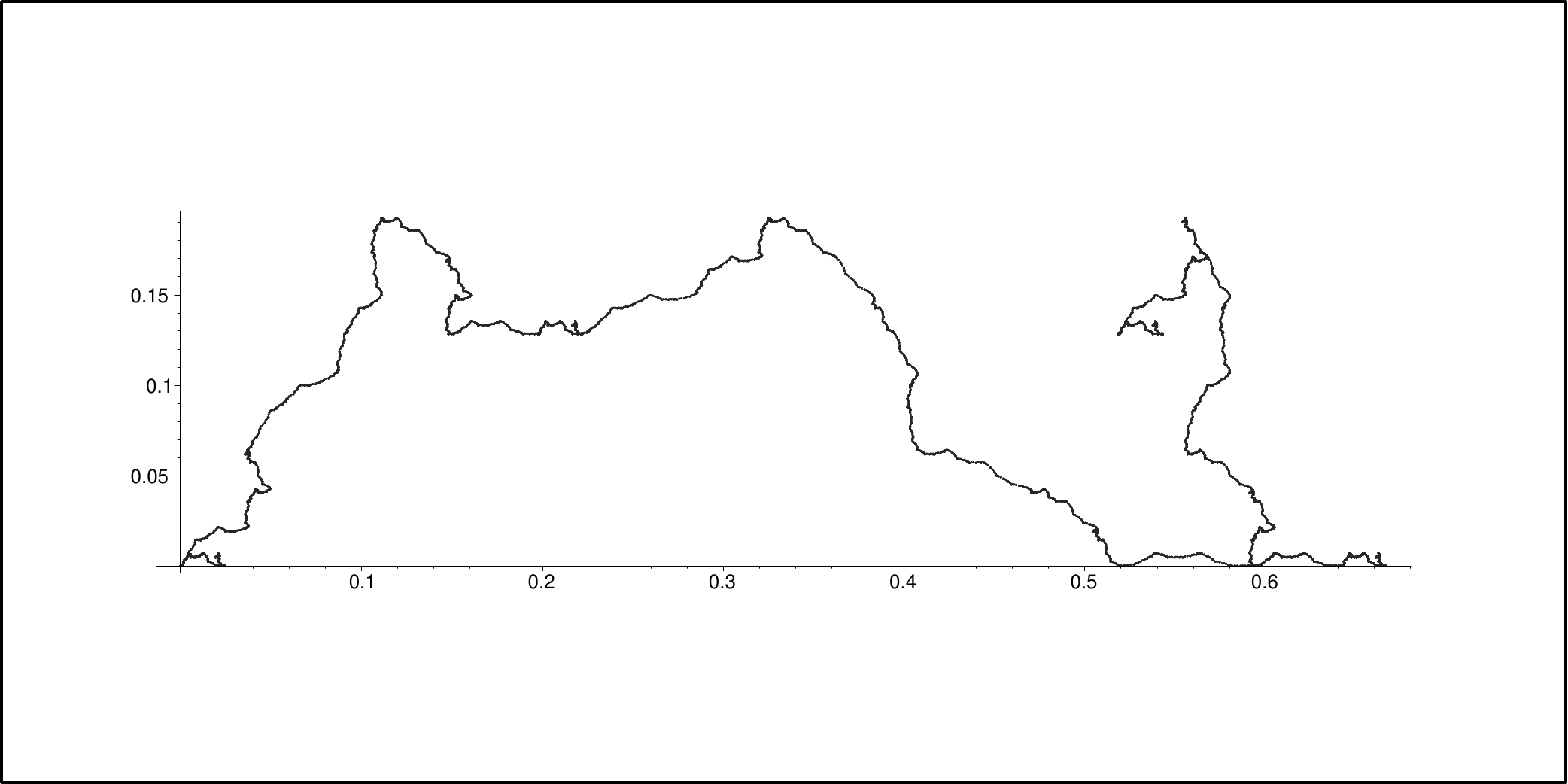} \\  
\includegraphics[width=0.33\linewidth]{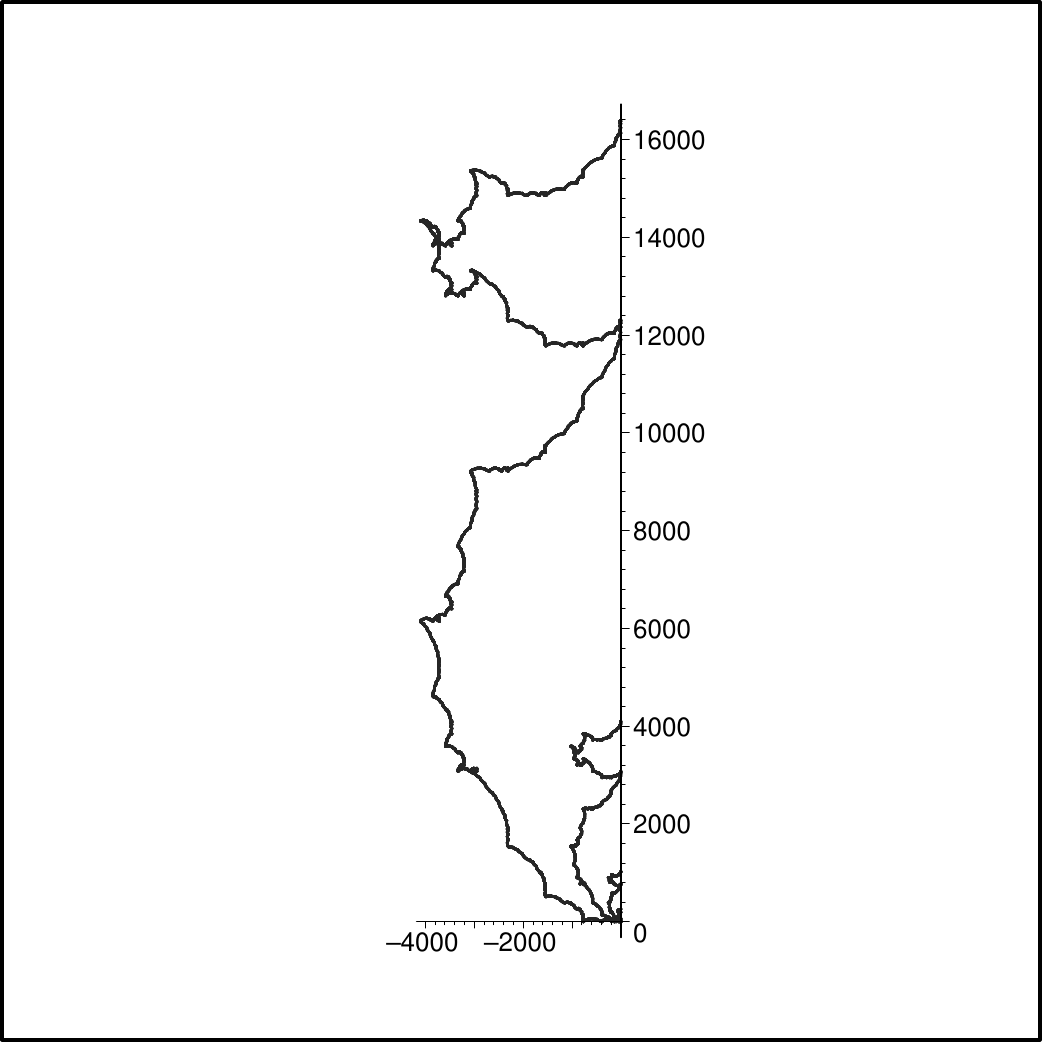}  
\includegraphics[width=0.66\linewidth]{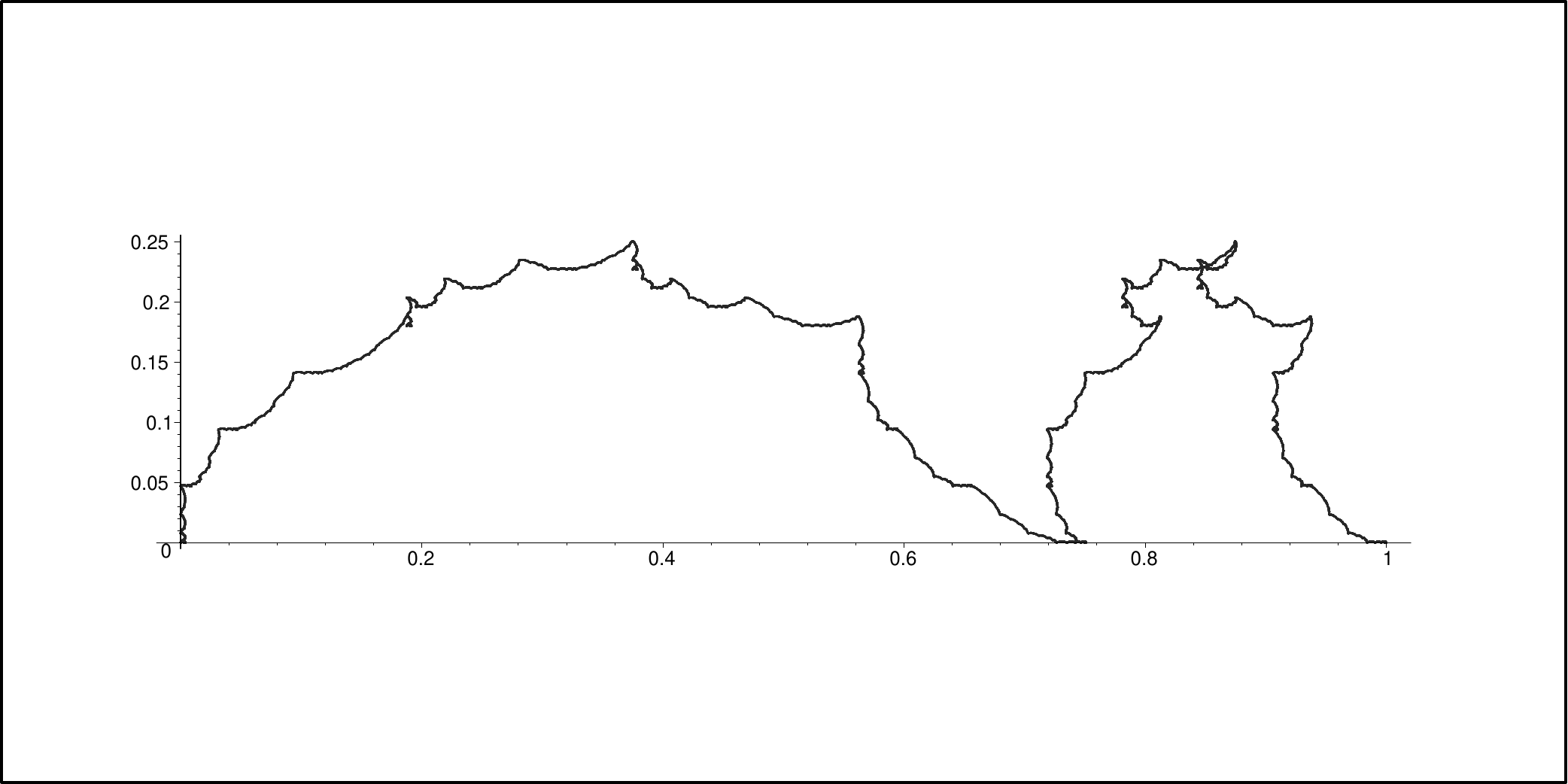}
  \end{center}
\caption{{\small The images of $\mathcal{D}_{b,\xi,w}(n)$ and their complex Takagi functions $\tau_{b,\xi,w}$ with weight function $w(k)=b-1-2k$ for bases $b=3$ (top) and $b=4$ (bottom), with $\xi=\exp(2\pi i/3)$ and $\xi=i$, respectively. The graphs of $\mathcal{D}_{b,\xi,w}(n)$ are taken out to $n=3^9$ and $n=4^8$ for bases $b=3$ and $b=4$, respectively.}}
\label{Fig:tauxi=34}
\end{figure}

Next, in Figure \ref{Fig:tauxi=34}, for the bases $b=3$ and $b=4$, fixing the weight function $w(k)=b-1-2k$ for $k\in\{0,1,\ldots,b-1\}$, we consider $\xi$ values related to the base $b$. In particular, we let $\xi=\exp(2i\pi/b)$ be the first primitive root of unity of order $b$. In this case, notice that the self-similar behaviour remains, but there is additional rotational structure. 

\vspace{.2cm}

\vspace{.2cm}

\begin{figure}[t]
\begin{center}
\begin{subfigure}{0.495\textwidth}
  \includegraphics[width=\linewidth]{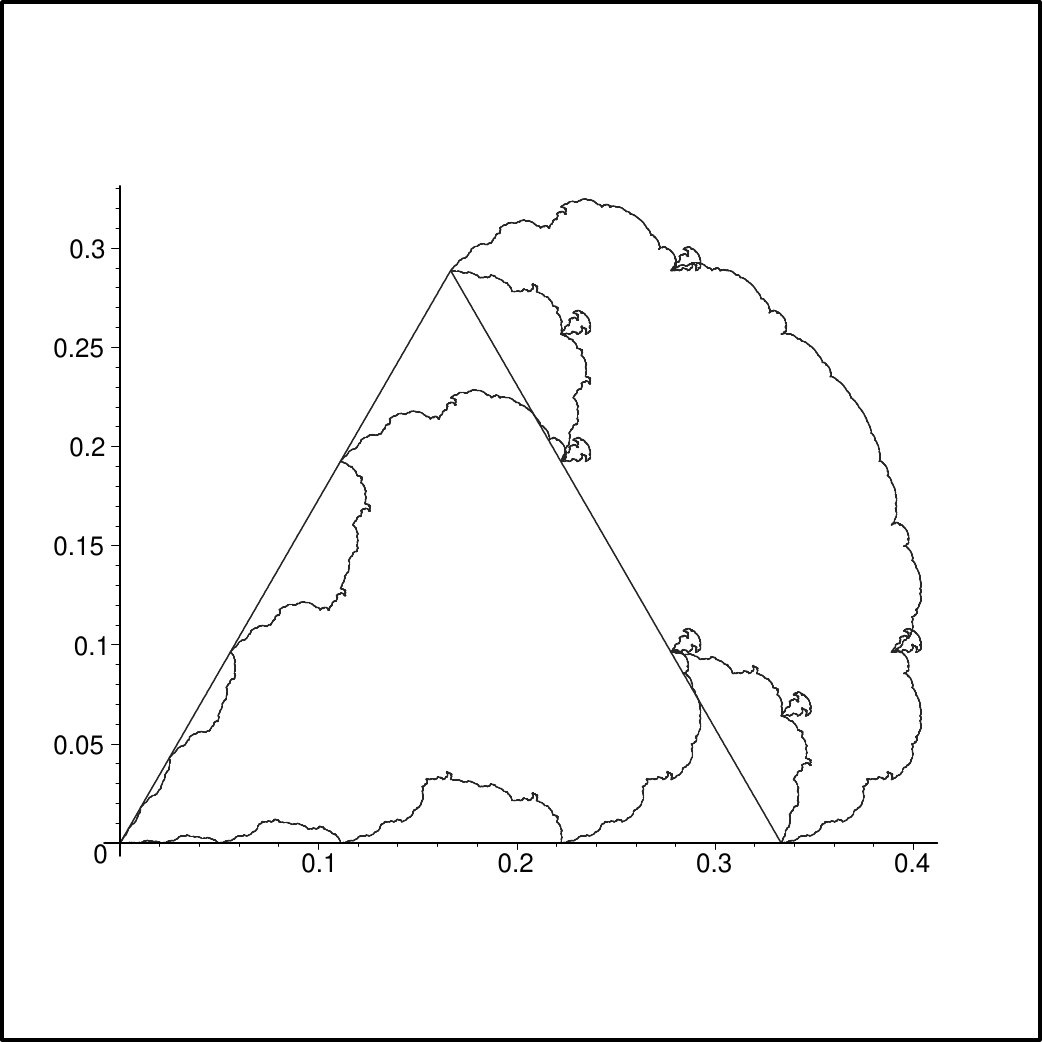}
  \includegraphics[width=0.495\linewidth]{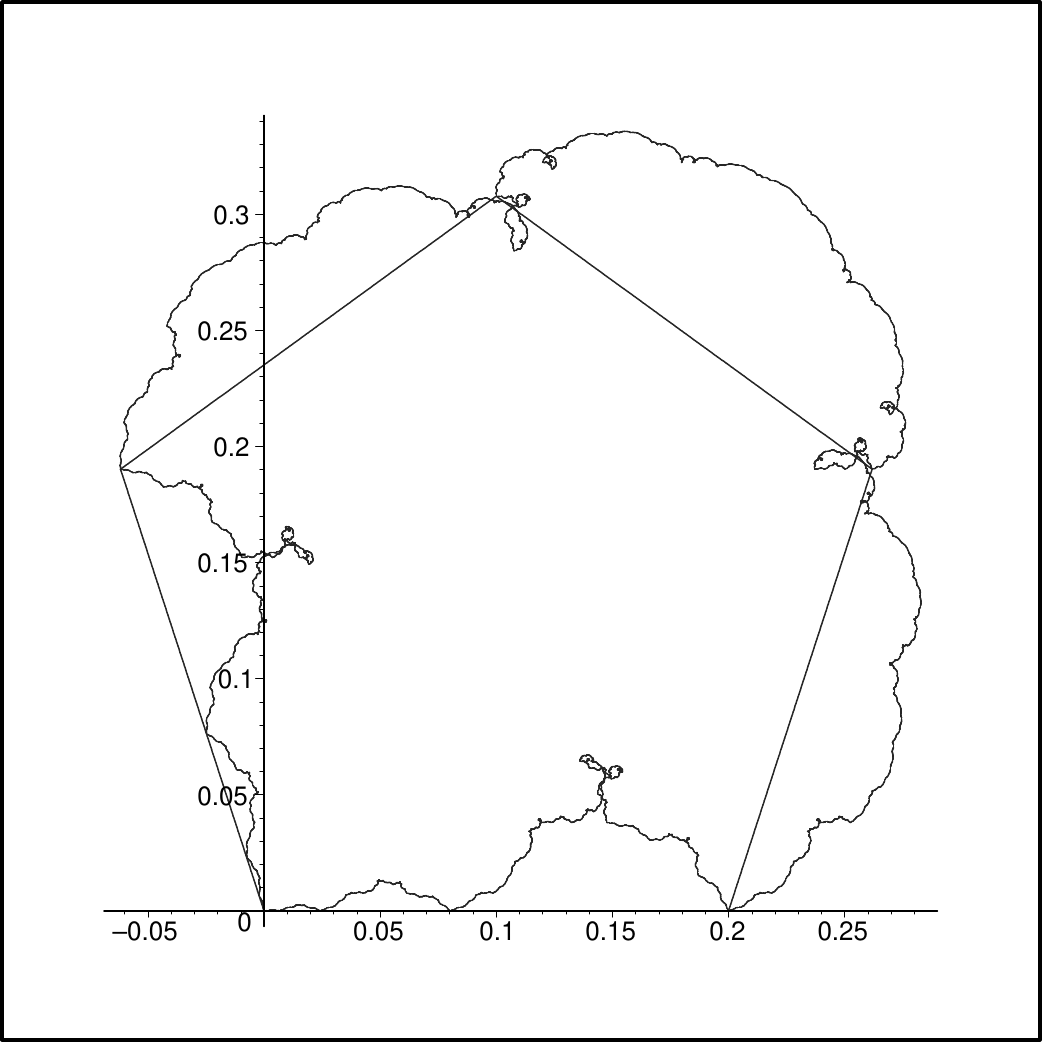}\,\includegraphics[width=0.495\linewidth]{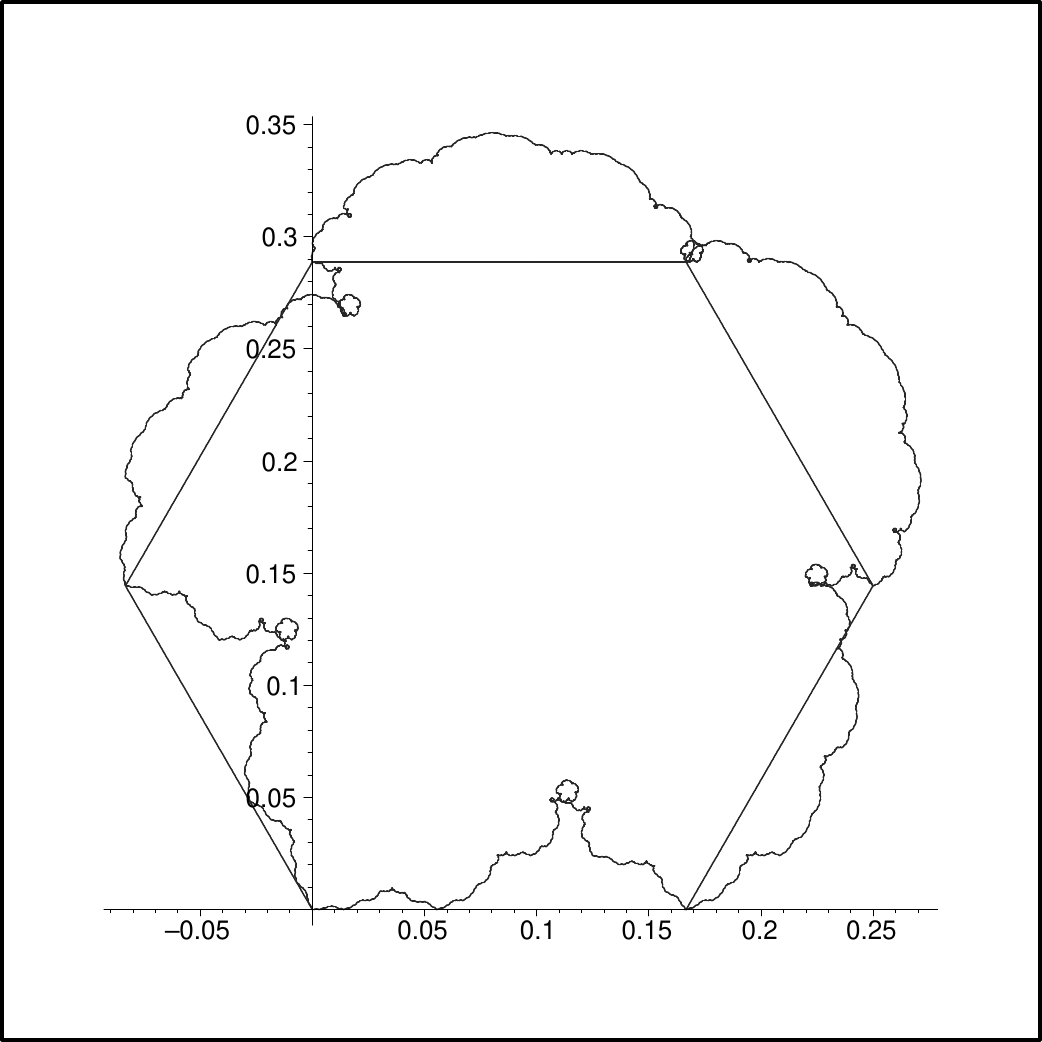}
\end{subfigure}
\begin{subfigure}{0.495\textwidth}
  \includegraphics[width=\linewidth]{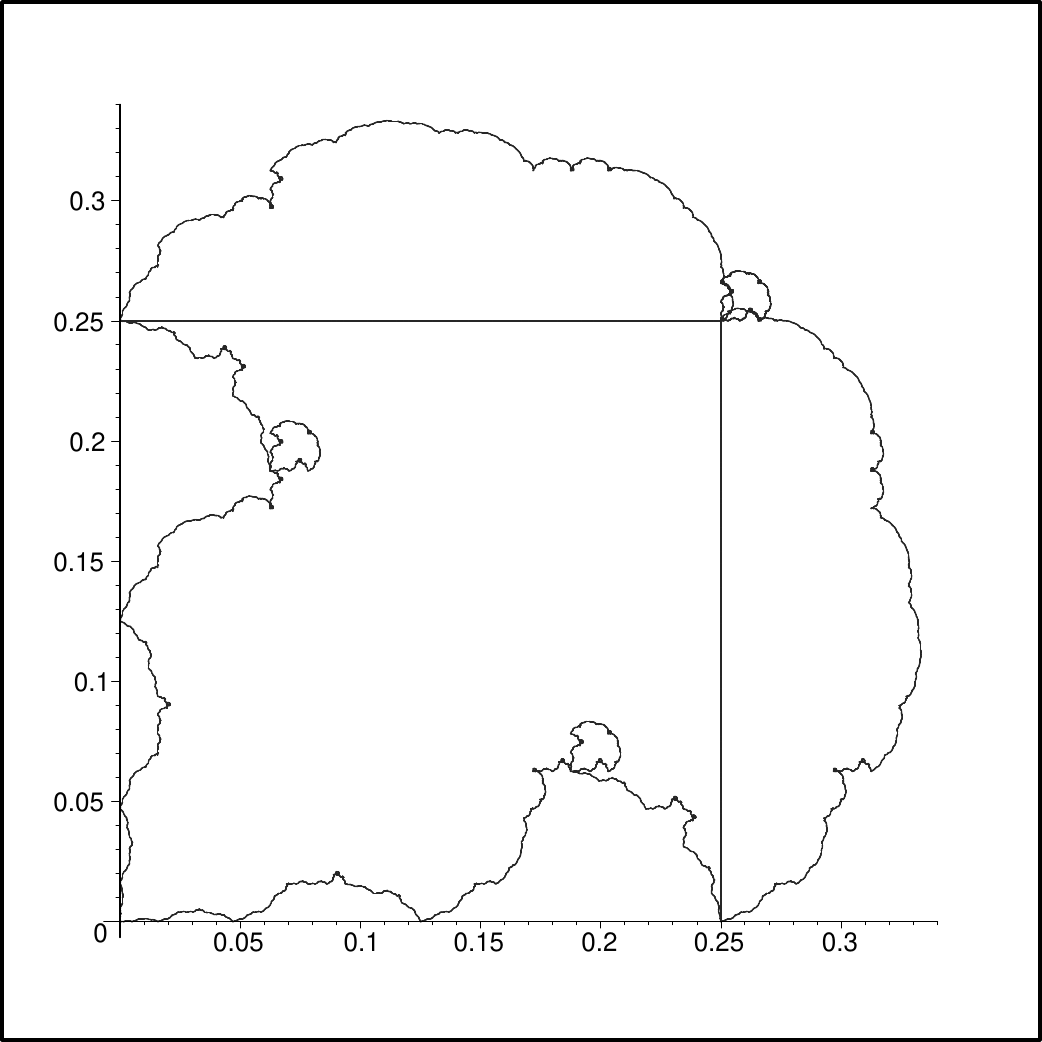}
  \includegraphics[width=0.495\linewidth]{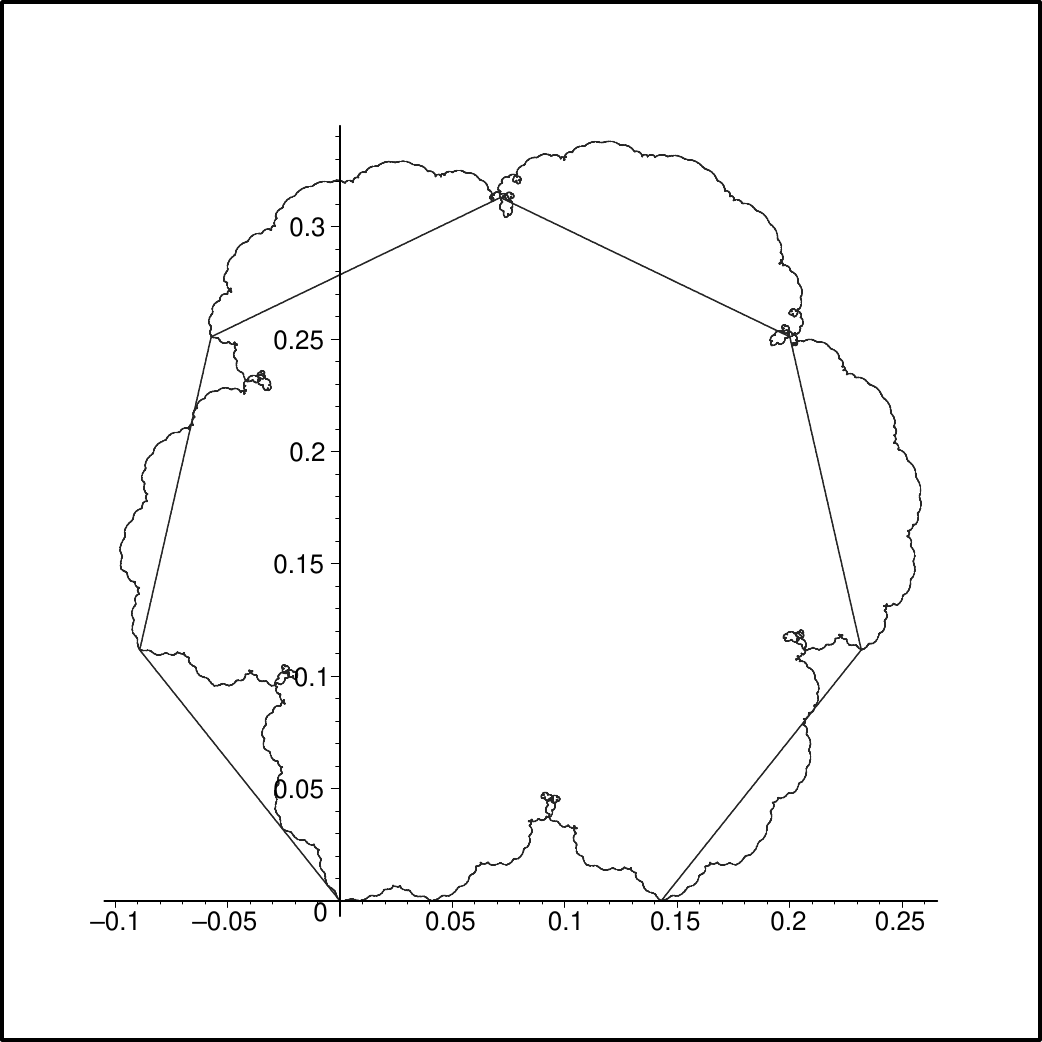}\,\includegraphics[width=0.495\linewidth]{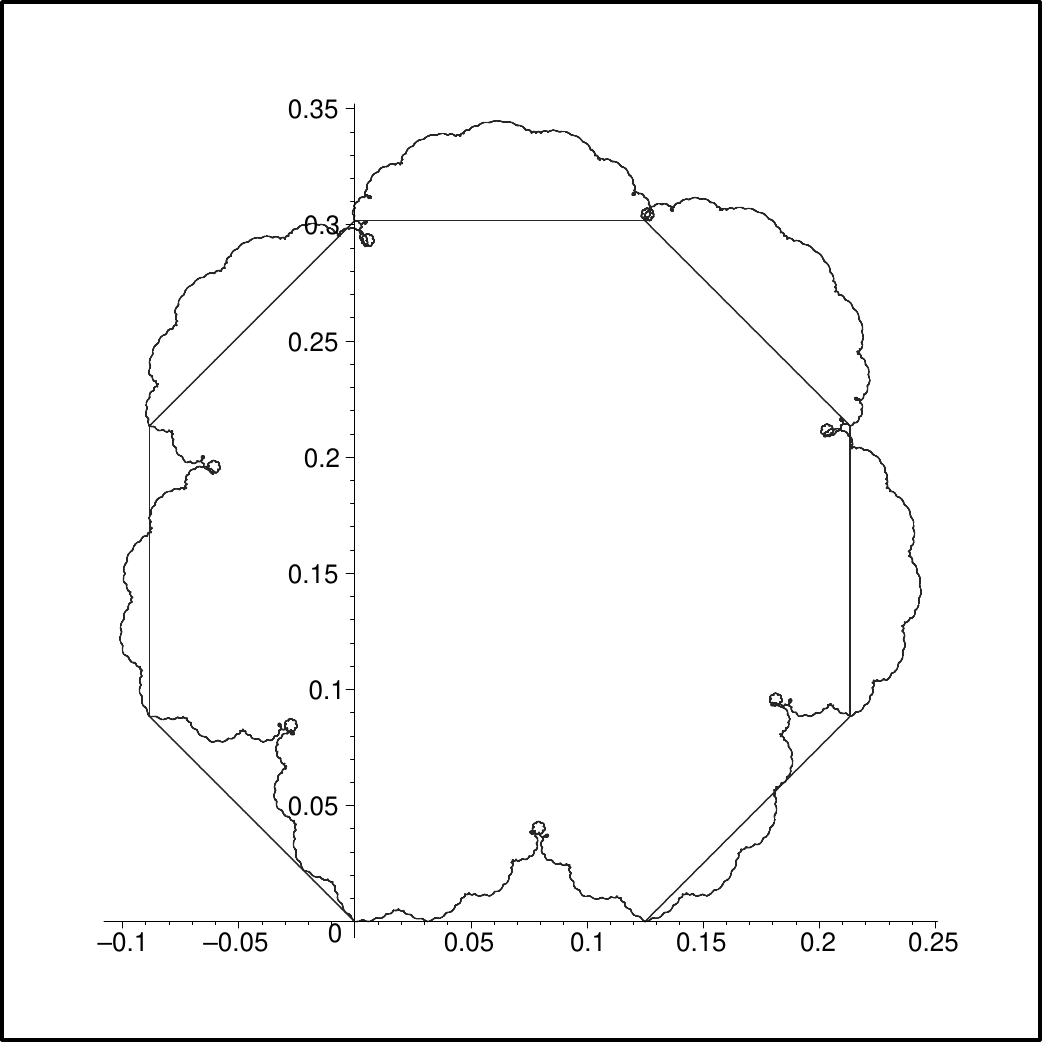}  
\end{subfigure}
\end{center}
\caption{{\small The images of complex Takagi functions $\tau_{b,1,w}$ plotted with their regular polygonal tent maps $T_{b,w}$ with weight function $w(k)=\exp(2\pi i k/b)$ for each of the bases $b=3,\ldots,8$, ordered left to right and top to bottom by increasing base.}}
\label{Fig:tauw=b}
\end{figure}

Finally, and in our opinion is probably the most interesting case, for a given base $b\geqslant 2$ and $\xi=1$, we consider the complex-valued weights $w(k)=\exp(2i\pi k/b)$ for $k\in\{0,1,\ldots,b-1\}$. Here, the associated tent functions $T_{b,w}$ are regular polygons with edge length $1/b$. In Figure~\ref{Fig:tauw=b}, we have plotted the resulting complex-valued generalised Takagi functions $\tau_{b,1,w}$ along with their tent functions. Here, understanding the limiting behaviour as the base $b$ grows is immediate, since it is clear (from antiquity) that the regular polygons limit to the circle.


\begin{proposition} Let $x\in[0,1]$, $\xi=1$ and for any base $b\geqslant 2$, let $w_b(k)=\exp(2i\pi k/b)$ for $k\in\{0,1,\ldots,b-1\}$. Then\vspace{-.25cm} $$\lim_{b\to\infty} \tau_{b,1,w_b}(x)=\frac{\exp(2\pi x)+i}{2\pi},$$ the circle in the complex plane of radius $1/(2\pi)$ centred at $i/(2\pi)$.
\end{proposition}

\section{Maxima and Fourier coefficients of generalised Takagi functions}\label{sec:Max}

With the examples of the last section in hand, in this section we focus on properties of the generalised Takagi functions with $\xi=1$ and $w(k)=b-1-2k$ for each $k\in\{0,1,\ldots,b-1\}$; indeed, throughout this section, we assume these values for $\xi$ and $w(k)$. We will first investigate the maximal values of $\tau_{b,1,w}$ and then, since $\tau_{b,1,w}$ is $1$-periodic, we compute its Fourier coefficients.
 
To this end, we start with the maximal values for odd bases.

\begin{proposition}\label{prop:MaxTakagiOdd} If $b\geqslant 2$ is an odd integer, then the maximum value of $\tau_{b,1,w}(x)$ for  $x\in[0,1]$ occurs only at $x=1/2$ and is equal to $(b+1)/4$.
\end{proposition}

\begin{proof} For any odd base, the tent map $T_{b,w}(x)$ takes all of its maximal values in the interval of length $1/b$ containing $1/2$; that is, in $\left[\frac{1}{2}-\frac{1}{2b},\frac{1}{2}+\frac{1}{2b}\right]$. Note that, using the definition in~\eqref{eq:TentMap}, the function $T_{b,w}(x)$ is constant in this interval with a value of $$T_{b,w}(1/2)=\frac{1}{b}\sum_{j=0}^{\frac{b-1}{2}-1}(b-1-2j)=\frac{b^2-1}{4b}.$$ Thus, the map $T_{b,w}(x)+\frac{1}{b}T_{b,w}(bx)$ takes all its maximal values in the interval of length $1/b^2$ around $1/2$, $\left[\frac{1}{2}-\frac{1}{2b^2},\frac{1}{2}+\frac{1}{2b^2}\right]$, in which the function is constant and has value $$T_{b,w}(1/2)+\frac{1}{b}T_{b,w}(b/2)=T_{b,w}(1/2)\left(1+\frac{1}{b}\right)=\frac{b^2-1}{4b}\left(1+\frac{1}{b}\right).$$ Continuing in this way, for each $m\geqslant 0$, we have that $\tau_{b,1,w}^{m}(x)\sum_{n=0}^{m} {T_{b,w}(b^nx)}/{b^n}$ takes all its maximal values in the interval of length $1/b^{m+1}$ around $1/2$, that is, $\left[\frac{1}{2}-\frac{1}{2b^{m+1}},\frac{1}{2}+\frac{1}{2b^{m+1}}\right]$, in which the function is constant and has value $$\tau_{b,1,w}^{m}(x)=\frac{b^2-1}{4b}\left(1+\frac{1}{b}+\cdots+\frac{1}{b^m}\right).$$ Taking the limit as $m\to\infty$, we have that the only maximum of $\tau_{b,1,w}(x)$ occurs at $$\lim_{m\to\infty}\left[\frac{1}{2}-\frac{1}{2b^{m+1}},\frac{1}{2}+\frac{1}{2b^{m+1}}\right]=\frac{1}{2},$$ and has value $\tau_{b,1,w}^{m}(1/2)=\frac{b^2-1}{4b}\sum_{n\geqslant 0}\frac{1}{b^n}=\frac{b+1}{4}.$
\end{proof}

For even bases, the calculation of maxima and their values is a bit more nuanced. We require the following lemma on the maximal values of the even base tent maps. 

\begin{lemma}\label{lem:TentMax} Suppose that $b\geqslant 2$ is an even integer. For the tent map $T_{b,w}(x)$, we have $$\max_{x\in[0,1]}\left(T_{b,w}(x)+\frac{1}{b}T_{b,w}(bx)\right)=\frac{b+1}{4}-\frac{1}{2b}.$$ Moreover, this maximum is achieved at every real number in the intervals $$\left[\frac{1}{2}-\frac{1}{2b},\frac{1}{2}-\frac{1}{2b}+\frac{1}{b^2}\right]\quad\mbox{and}\quad\left[\frac{1}{2}+\frac{1}{2b}-\frac{1}{b^2},\frac{1}{2}+\frac{1}{2b}\right].$$
\end{lemma}

\begin{proof} Since $T_{b,w}(x)$ is symmetric around $1/2$ in the interval $[0,1]$, we consider only the maxima in $[0,1/2]$---the result will hold for the reflection around $1/2$ by symmetry. Since the function $\frac{1}{b}T_{b,w}(bx)$ is $(1/b)$-periodic and the function $T_{b,w}(x)$ is strictly increasing in $[0,1/2]$, we can restrict our search for maxima to the interval $\left[\frac{1}{2}-\frac{1}{b},\frac{1}{2}\right]$. Moreover, since $T_{b,w}(x)$ is increasing on this interval, and the maximum of $\frac{1}{b}T_{b,w}(bx)$ in this interval happens in the centre of the interval, we can further restrict our search for maxima to the second half of this interval, in particular, to $\left[\frac{1}{2}-\frac{1}{2b},\frac{1}{2}\right]$. Furthermore, since $T_{b,w}(x)+\frac{1}{b}T_{b,w}(bx)$ is a piecewise linear function, which is linear in the subintervals $$I_k:=\left[\frac{1}{2}-\frac{1}{b}+\frac{k}{b^2},\frac{1}{2}-\frac{1}{b}+\frac{k+1}{b^2}\right]\subseteq\left[\frac{1}{2}-\frac{1}{2b},\frac{1}{2}\right]$$ for each $k\in\left\{\frac{b}{2},\frac{b}{2}+1,\ldots,b-1\right\}$, we can further restrict our search to the endpoints of these subintervals.

To this end, we note that for and $x\in I_k$, we have $\{bx\}\in\left[\frac{k}{b},\frac{k+1}{b}\right]$, and so using the definition of $T_{b,\xi,w}(x)$ in \eqref{eq:TentMap}, for the left endpoint $y_k:=\frac{1}{2}-\frac{1}{b}+\frac{k}{b^2}$ of $I_k$, we have 
\begin{align*}T_{b,w}(y_k)+\frac{1}{b}T_{b,w}(by_k)&=y_k-\frac{b/2-1}{b}+\frac{1}{b}\left(\frac{b}{2}+1\right)\left(\frac{b}{2}-1\right)\\
&\qquad\qquad\qquad+\frac{1}{b}\left((b-1-2k)\left(\{by_k\}-\frac{k}{b}\right)+\frac{(b-k)k}{b}\right)\\
&=\frac{k}{b^2}+\frac{1}{b}\left(\frac{b}{2}+1\right)\left(\frac{b}{2}-1\right)+\frac{(b-k)k}{b^2}\\
&=\frac{(b+1-k)k}{b^2}+\frac{1}{b}\left(\frac{b}{2}+1\right)\left(\frac{b}{2}-1\right),
\end{align*} where we have used that $\frac{1}{b}\sum_{j=0}^{k-1}(b-1-2j)=\frac{(b-k)k}{b}\big|_{k=\frac{b}{2}-1}=\frac{1}{b}\left(\frac{b}{2}+1\right)\left(\frac{b}{2}-1\right)$. Thus, for $k\in\left\{\frac{b}{2},\frac{b}{2}+1,\ldots,b-1\right\}$, the maximum of $T_{b,w}(y_k)+\frac{1}{b}T_{b,w}(by_k)$ occurs at the maximum of $(b+1-k)k$, which occurs at both $k=\frac{b}{2}$ and $k=\frac{b}{2}+1$, and so $T_{b,w}(x)+\frac{1}{b}T_{b,w}(bx)$ is maximal for each $x\in I_{b/2}$, which proves the second part of the lemma. Finally, plugging in $k=b/2$ provides the maximum value of $$\frac{(b+1-b/2)(b/2)}{b^2}+\frac{1}{b}\left(\frac{b}{2}+1\right)\left(\frac{b}{2}-1\right)=\frac{b+1}{4}-\frac{1}{2b},$$ which finishes the proof of the lemma.
\end{proof}

\begin{proposition}\label{prop:MaxTakagiEven} Suppose that $b\geqslant 2$ is an even integer. The maximum value of $\tau_{b,1,w}$ is ${b(b+2)}/{(4(b+1))}$ and the set ${\rm Max}(\tau_{b,1,w})$ of maxima are those real numbers in $[0,1]$ whose base-$b^2$ expansions contain only the digits $\frac{b^2-b}{2}$ and $\frac{b^2+b-2}{2}$.
\end{proposition}

\begin{proof} By Lemma \ref{lem:TentMax}, we have that for any $x\in[0,1]$, $$\tau_{b,1,w}(x)=
\sum_{n\geqslant 0}\left(T_{b,w}(b^{2n}x)+\frac{1}{b}T_{b,w}(b^{2n+1}x)\right)\frac{1}{b^{2n}}\leqslant \left(\frac{b+1}{4}-\frac{1}{2b}\right)\sum_{n\geqslant 0}\frac{1}{b^{2n}}=\frac{b(b+2)}{4(b+1)}.$$ Moreover, this inequality is an equality if and only if $x\in[0,1]$ such that $$T_{b,w}(b^{2n}x)+\frac{1}{b}T_{b,w}(b^{2n+1}x)=\frac{b+1}{4}-\frac{1}{2b}$$ for each $n\geqslant 0$. According to Lemma \ref{lem:TentMax}, this is attained precisely when $$\{b^{2n}x\}\in M:=\left[\frac{1}{2}-\frac{1}{2b},\frac{1}{2}-\frac{1}{2b}+\frac{1}{b^2}\right]\cup\left[\frac{1}{2}+\frac{1}{2b}-\frac{1}{b^2},\frac{1}{2}+\frac{1}{2b}\right]$$ for each $n\geqslant 0$. Rewriting $M$ to see its digital structure, we obtain $$M=\left[\frac{1}{b^2}\left(\frac{b^2-b}{2}\right),\frac{1}{b^2}\left(\frac{b^2-b}{2}+1\right)\right]\cup\left[\frac{1}{b^2}\left(\frac{b^2+b-2}{2}\right),\frac{1}{b^2}\left(\frac{b^2+b-2}{2}+1\right)\right].$$ One can now immediately read off from this description of $M$ that the set of $x\in[0,1]$ for which $\{b^{2n}x\}\in M$ for every $n\geqslant$ is precisely the set of real numbers in $[0,1]$ whose base-$b^2$ expansions contain only the digits $\frac{b^2-b}{2}$ and $\frac{b^2+b-2}{2}$.
\end{proof}

Proposition \ref{prop:MaxTakagiEven} provides a complete description of the level set of the maximal values of the generalised Takagi function $\tau_{b,1,w}(x)$ for $x\in[0,1]$. This was done in the case of the standard Takagi function by  Martynov \cite{M1982}. This set is clearly uncountable, and, it turns out, it has positive Hausdorff dimension. Indeed, one has that $$\dim_{H}{\rm Max}(\tau_{b,1,w})=\frac{\log(2)}{\log b^2}=\frac{\log 2}{2\log b},$$ since ${\rm Max}(\tau_{b,1,w})$ is a standard `missing digit set'. Another interesting property to note is that ${\rm Max}(\tau_{b,1,w})$ contains infinitely many rational numbers. The fact that this set contains just one rational number implies that the set of $3\times 3$ integer matrices $\mathcal{D}:=\{{\bf D}_0,{\bf D}_1,\ldots,{\bf D}_{b-1}\}$ from Proposition \ref{prop:Disbreg} satisfies the finiteness property; see Coons \cite{C2017}. Let $\rho(\cdot)$ denote the spectral radius of a matrix. The {\em joint spectral radius} of a finite set of matrices $\mathcal{B}=\{{\bf B}_0,{\bf B}_1,\ldots, {\bf B}_{k-1}\}$, denoted $\rho^*(\mathcal{B})$, is defined as the real number $$\rho^*(\mathcal{B})=\limsup_{n\to\infty}\max_{0\leqslant i_0,i_1,\ldots,i_{n-1}\leqslant k-1}\left\| {\bf B}_{i_0}{\bf B}_{i_1}\cdots{\bf B}_{i_{n-1}}\right\|^{1/n},$$ where $\|\cdot\|$ is any (submultiplicative) matrix norm. This quantity was introduced by Rota and Strang \cite{RS1960} and has a wide range of applications \cite{J2009}. The finite set of matrices $\mathcal{B}$ is said to satisfy the {\em finiteness property} provided there is a finite product ${\bf B}_{i_0}\cdots {\bf B}_{i_{m-1}}$ of matrices from $\mathcal{B}$ such that $\rho({\bf B}_{i_0}\cdots {\bf B}_{i_{m-1}})^{1/m}=\rho^*(\mathcal{B}).$ Lagarias and Wang \cite{LW1995} conjectured that the finiteness property holds for all finite sets of real matrices, though this was shown to be false, first by Bousch and Mairesse~\cite{BM} then constructively by Hare, Morris, Sidorov and Theys \cite{HMST}. The finiteness conjecture for rational matrices---equivalent to that for integer matrices---remains open. In this context, we find it a point of interest that the set $\mathcal{D}$ satisfies the finiteness property.

Now, since the generalised Takagi function $\tau_{b,1,w}(x)$ is $1$-periodic it has a Fourier expansion. To calculate this, we start with the Fourier expansions of the tent maps $T_{b,w}(x)$. Note that for the specific weight function $w(k)=b-1-2k$, the definition of the tent map $T_{b,w}(x)$ in the interval $[0,1]$ simplifies to $$T_{b,w}(x):= (b-1-2k)x+\frac{(k+1)k}{b}\quad\mbox{for}\ x\in\left[\frac{k}{b},\frac{k+1}{b}\right],$$ for each $k\in\{0,1,\ldots,b-1\}$.

\begin{lemma}\label{lem:tentfourier} The tent map $T_{b,w}(x)$ has Fourier expansion $T_{b,w}(x)=\sum_{n\in\mathbb{Z}}a_n e^{-2\pi i nx}$, where $a_0=\frac{b^2-1}{6b}$, and for $n\neq 0$, $$a_{n}=a_{-n}=\begin{cases} 0 & \mbox{if $b$ divides $n$,}\\ \frac{-b}{2\pi^2n^2} & \mbox{otherwise}.\end{cases}$$
\end{lemma}

\begin{proof} We first calculate $a_0$ using the simplified definition of the tent map. We have 
\begin{multline*} a_0 = \int_0^1 T_{b,w}(x) {\rm\, d}x
=\sum_{k=0}^{b-1} \int_{\frac{k}{b}}^{\frac{k+1}{b}} \left((b-1-2k)x+\frac{(k+1)k}{b}\right){\rm\, d}x\\
=\sum_{k=0}^{b-1} \left((b-1-2k)\left(\frac{2k+1}{2b^2}\right)+\frac{(k+1)k}{b^2}\right)
=\frac{1}{b^2}\sum_{k=0}^{b-1}\left(\frac{b-1}{2}+(b-1)k-k^2\right)\\
=\frac{1}{b^2}\left(\frac{(b-1)b}{2}+\frac{(b-1)^2b}{2}-\frac{(b-1)b(2b-1)}{6}\right)=\frac{b^2-1}{6b}.
\end{multline*} 

Since the tent map is an even function, we have $a_n=a_{-n}$. Suppose that $n\neq 0$. Then, 
\begin{align*}a_{-n} &= \int_0^1 T_{b,w}(x) e^{2\pi i n x}{\rm\, d}x\\
&=\sum_{k=0}^{b-1}\int_\frac{k}{b}^\frac{k+1}{b} \left((b-1-2k)x+\frac{(k+1)k}{b}\right)e^{2\pi i n x}{\rm\, d}x\\
&=\frac{-1}{(2\pi n)^2}\sum_{k=0}^{b-1}\left(A(n,k)e^{2\pi i n \frac{k+1}{b}}-B(n,k)e^{2\pi i n \frac{k}{b}}\right)
\end{align*} where $A(n,k)$ and $B(n,k)$ are given by
\begin{align*} 
A(n,k)&=\left(\frac{b-2}{b}2\pi i n+2\right)\hspace{-.1cm}k -\frac{2\pi i n}{b}k^2-(b-1)+\frac{b-1}{b}2\pi i n\\
B(n,k)&=\left(2\pi i n+2\right)\hspace{-.05cm}k -\frac{2\pi i n}{b}k^2-(b-1).
\end{align*} To deal with the sums with $k^2$, we add and subtract a couple of terms to $A(n,k)$ to obtain
\begin{align*}
A(n,k)&=\left(\frac{b-2}{b}2\pi i n+2\right)\hspace{-.1cm}k -\frac{2\pi i n}{b}k^2-(b-1)+\frac{b-1}{b}2\pi i n-\frac{2\pi i n}{b}(2k+1-2k-1)\\
&=(2\pi i n+2)k -\frac{2\pi i n}{b}(k+1)^2-(b-1)+2\pi i n.
\end{align*} Using this expression for $A(n,k)$ and noting that $e^{2\pi i n \frac{k+1}{b}}=e^{2\pi i n \frac{1}{b}}e^{2\pi i n \frac{k}{b}},$ collecting the terms with the same powers of $k$, we have \begin{multline*}a_{-n}= \frac{-1}{(2\pi n)^2}\left[(2\pi i n+2)
\sum_{k=0}^{b-1}ke^{2\pi i n \frac{k+1}{b}}-
\frac{2\pi i n}{b}\sum_{k=0}^{b-1}(k+1)^2e^{2\pi i n \frac{k+1}{b}}\right.\\
-
(b-1-2\pi i n)\sum_{k=0}^{b-1}e^{2\pi i n \frac{k+1}{b}}-(2\pi i n+2)
\sum_{k=0}^{b-1}ke^{2\pi i n \frac{k}{b}}\\
\left.+
\frac{2\pi i n}{b}\sum_{k=0}^{b-1}k^2e^{2\pi i n \frac{k}{b}}+
(b-1)\sum_{k=0}^{b-1}e^{2\pi i n \frac{k}{b}}\right].
\end{multline*} When combined, the sums with $k^2$ and $(k+1)^2$ give $$\sum_{k=0}^{b-1}\left(-(k+1)^2e^{2\pi i n\frac{k+1}{b}}+k^2e^{2\pi i n\frac{k}{b}}\right)=\sum_{k=0}^{b-1}k^2 e^{2\pi i n\frac{k}{b}}-\sum_{k=1}^{b}k^2e^{2\pi i n\frac{k}{b}}=-b^2.$$ Thus, we have 
\begin{multline}\label{eq:aminusn} a_{-n}= \frac{-1}{(2\pi n)^2}\left[(2\pi i n+2)
\sum_{k=0}^{b-1}ke^{2\pi i n \frac{k+1}{b}}-
(b-1-2\pi i n)\sum_{k=0}^{b-1}e^{2\pi i n \frac{k+1}{b}}\right.\\ 
\left.-(2\pi i n+2)
\sum_{k=0}^{b-1}ke^{2\pi i n \frac{k}{b}}+
(b-1)\sum_{k=0}^{b-1}e^{2\pi i n \frac{k}{b}}-2\pi i n b\right].
\end{multline} 

If $n=bm$ is a multiple of $b$, then each of the exponentials is equal to one, so that the value in the braces in \eqref{eq:aminusn} is $$(2\pi i n+2)\sum_{k=0}^{b-1}k-(b-1-2\pi i n)b-(2\pi i n+2)\sum_{k=0}^{b-1}k+(b-1)b-2\pi i n b=0,$$ and so $a_{bm}=a_{-bm}=0$.

If $n$ is not a multiple of $b$, then the complete sums over the roots of unity are equal to zero, so, using that $\sum_{k=0}^{b-1}ke^{2\pi i n \frac{k}{b}}=b/(e^{2\pi i/b}-1)$, which can be proved using standard polynomial identities, $a_{-n}$ becomes, via \eqref{eq:aminusn} $$a_{-n}= \frac{-1}{(2\pi n)^2}\left[(2\pi i n+2)e^{2\pi i n/b}\frac{b}{e^{2\pi i n/b}-1}-(2\pi i n+2)
\frac{b}{e^{2\pi i n/b}-1}-2\pi i n b\right]=\frac{-b}{2\pi^2n^2},$$ which finishes the proof of the lemma.
\end{proof}

Lemma \ref{lem:tentfourier} gives that the Fourier coefficients $a_{m,\ell}$ of $T_{b,w}(b^mx)$ defined by $$T_{b,w}(b^mx)=\sum_{\ell\in\mathbb{Z}}a_{m,\ell}e^{-2\pi i \ell x}=\sum_{n\in\mathbb{Z}}a_ne^{-2\pi i nb^mx},$$ satisfy $a_{m,\ell}=0$ if $b^m$ does not divide $\ell$, and $a_{m,\ell}=a_{\ell/b^m}$ if $b^m$ does divide $\ell$. Thus, since all of the series involved converge uniformly, we have $$c_0=\sum_{n\geqslant 0}\frac{a_0}{b^n}=\frac{b^2-1}{6b}\left(\frac{b}{b-1}\right)=\frac{b+1}{6},$$ and for $n\neq 0$ with $|n|=b^mN$ where $\gcd(b,N)=1$, we have $$c_n=\sum_{j\geqslant 0}\frac{a_{j,n}}{b^j}=\sum_{j\geqslant 0}\frac{a_{n/b^j}}{b^j}=\sum_{j=0}^m\frac{a_{b^{m-j}N}}{b^j}=\frac{a_N}{b^m},$$ since, again by Lemma \ref{lem:tentfourier}, $a_k=0$ for any $k$ that is a multiple of $b$. One final application of Lemma \ref{lem:tentfourier} provides a proof of the following result.

\begin{proposition} The generalised Takagi function has Fourier expansion $$\tau_{b,1,w}(x)=\sum_{n\in\mathbb{Z}}c_ne^{-2\pi i nx},$$ where $c_0=\int_0^1 \tau_{b,1,w}(x){\rm\, d}x= \frac{b+1}{6}$ and for $n\neq 0$ with $|n|=2^mN$, $$c_n=c_{-n}=\frac{-1}{2b^{m-1}\pi^2N^2}.$$
\end{proposition}

\section{Concluding Remarks}

In this paper, we constructed new generalisations of the Takagi function. Our generalisations were based on certain digit sums and tent maps as well as a complex parameter. We also related these to concrete matrix constructions, which may be used to associate the full theory behind regular sequences. While we examined maxima to an extent and provided Fourier expansions, much can still be asked. The level set structure could be examined, perhaps generalising results of Lagarias and Maddock \cite{LM2012} and Allaart \cite{A2014}. We neglected to investigate the conjugate Takagi function for these generalisations (see Lagarias \cite[Sec.~6]{L2012}), and doing so may help with the open questions surrounding the standard conjugate Takagi function. As with most focussed studies, which ours certainly is, it would be even more interesting to relate these to some other structures in mathematics. We leave the reader with a final comment to this effect, relating the zeros of Littlewood polynomials to values of generalised Takagi functions. The relationship to Littlewood polynomials is not new. Recently, Han and Schied~\cite{HS2022} considered this relationship, though in a different context.

Consider $\tau_{2,z,w}(x)$ where $\xi=z$ is left unspecified for now, and $w(k)=1-2k$ for $k\in\{0,1\}$ is the weight function we focussed most on in Section \ref{sec:Max}. Under these constraints, for $(n)_2=b_sb_{s-1}\cdots b_1b_0$, the $(2,z,w)$-deficit digit function yields
$$\frac{1}{z}D_{2,z,w}(n)= z \big((-1)^{b_0} z^{s-2} + \dots +(-1)^{b_{s-1}}\big)=:{\rm LP}_n(z).$$
Assuming that $n\geqslant 2$, we may ignore the trivial factor of $z$ and observe that the functions sequence of values of $D_{2,z,w}(n)$ give an enumeration of the Littlewood polynomials (${\rm LP}_n(z)$)---a special, and well-studied, class of polynomials whose coefficients are all equal to $1$ or $-1$. Applying Proposition \ref{prop:xiDtau}, $${\rm LP}_n(z)\hspace{-.05cm}=\hspace{-.05cm}\frac{\mathcal{D}_{2,z,w}(n+1)-\mathcal{D}_{2,z,w}(n)}{z}\hspace{-.05cm}=2^{\lfloor \log_2 (n+1)\rfloor} \tau_{2,z,w}\hspace{-.05cm}\Big(\frac{n+1}{2^{\lfloor\log_2 (n+1)\rfloor}}\Big)-2^{\lfloor \log_2 n\rfloor} \tau_{2,z,w}\hspace{-.05cm}\Big(\frac{n}{2^{\lfloor\log_2 n\rfloor}}\Big).$$ This relationship allows us to look for zeros of ${\rm LP}_n(z)$. In this context, we can simplify the relationship with $\tau_{2,z,w}$ a bit, since if $\lfloor \log_2 (n+1)\rfloor\neq \lfloor \log_2 n\rfloor$, then $$\tau_{2,z,w}\Big(\frac{n+1}{2^{\lfloor\log_2 (n+1)\rfloor}}\Big)=0\quad\mbox{and}\quad\tau_{2,z,w}\Big(\frac{n}{2^{\lfloor\log_2 (n+1)\rfloor}}\Big)\neq 0.$$ Thus we may assume that $\lfloor \log_2 (n+1)\rfloor= \lfloor \log_2 n\rfloor$ and so, excluding the case of $n=2^m-1$ for some $m$, we have $${\rm LP}_n(z)=2^{\lfloor \log_2 n\rfloor}\left( \tau_{2,z,w}\hspace{-.05cm}\Big(\frac{n+1}{2^{\lfloor\log_2 (n+1)\rfloor}}\Big)- \tau_{2,z,w}\hspace{-.05cm}\Big(\frac{n}{2^{\lfloor\log_2 n\rfloor}}\Big)\right).$$ So, to find roots of the Littlewood polynomial ${\rm LP}_n(z)$, one needs to find $z$ such that $$\tau_{2,z,w}\hspace{-.05cm}\Big(\frac{n+1}{2^{\lfloor\log_2 (n+1)\rfloor}}\Big)= \tau_{2,z,w}\hspace{-.05cm}\Big(\frac{n}{2^{\lfloor\log_2 n\rfloor}}\Big).$$ Of course, we left $z$ unspecified for this exact reason. And here, we are fortunate, because for diadic rationals, the Takagi function $\tau_{2,z,w}$ always converges---in fact, it is a finite sum---so there is no need restrict $z$ to the open disc of radius $2$. Moreover, Lemma \ref{lem:taum} implies that the equality of the Takagi function on these two consecutive diadic rationals forces the partial sum to be constant between them, that is,
$$\tau_{2,z,w}^{\lfloor \log_2 n \rfloor-1}(x) = \tau_{2,z,w}\hspace{-.05cm}\Big(\frac{n}{2^{\lfloor\log_2 n\rfloor}}\Big)$$
for $x\in \Big[\frac{n}{2^{\lfloor \log_2 n\rfloor}}, \frac{n+1}{2^{\lfloor \log_2 n\rfloor}}\Big]$. Expanding the definition of $\tau_{2,z,w}$, one arrives at the functional equation
\begin{align*}
	\tau_{2,z,w}(x) &= \sum_{m\geq 0} T_{2,w}\Big(2^mx\Big) \Big(\frac{z}{2}\Big)^m \\
	&= \tau_{2,z,w}\hspace{-.05cm}\Big(\frac{n}{2^{\lfloor\log_2 n\rfloor}}\Big) + \sum_{m\geq \lfloor \log_2 n \rfloor} T_{2,w}\Big(2^m x\Big) \Big(\frac{z}{2}\Big)^m \\
	&= \tau_{2,z,w}\hspace{-.05cm}\Big(\frac{n}{2^{\lfloor\log_2 n\rfloor}}\Big) + \Big(\frac{z}{2}\Big)^{\lfloor \log_2 n \rfloor}\tau_{2,z,w}\Big(2^{\lfloor\log_2 n\rfloor}x\Big)
\end{align*}
for $x\in \Big[\frac{n}{2^{\lfloor \log_2 n\rfloor}}, \frac{n+1}{2^{\lfloor \log_2 n\rfloor}}\Big]$. Equivalently, this provides that $z$ is a root of ${\rm LP}_n$ if and only if there is a self-symmetry of the graph of $\tau_{2,z,w}$ on $[0,1]$ given by
$$\begin{pmatrix}
	x \\
	\tau_{2,z,w}(x)
\end{pmatrix} \mapsto \Big(\frac{z}{2}\Big)^{\lfloor\log_2 n \rfloor}\begin{pmatrix}
x \\
\tau_{2,z,w}(x)
\end{pmatrix} + \begin{pmatrix}
	\frac{n}{2^{\lfloor \log_2 n\rfloor}} - 1\\
	\tau_{2,z,w}\hspace{-.05cm}\big(\frac{n}{2^{\lfloor\log_2 n\rfloor}}\big)
\end{pmatrix}.$$ As an example, consider the Littlewood polynomial $z-1$ which has one root at $z=1$. In the enumeration above, we find that ${\rm LP}_6(z)=z(z-1)$ as $(6)_{2}=110$, while the Takagi function corresponding to $z=1$ is the usual Takagi function $\tau_{2,1,w}=\tau$. In particular, this provides us with a self-symmetry given by 
$$\begin{pmatrix}
	x \\
	\tau(x)
\end{pmatrix} \mapsto \frac{1}{4}\begin{pmatrix}
	x \\
	\tau(x)
\end{pmatrix} + \begin{pmatrix}
	\frac{1}{2}\\
	\frac{1}{2}
\end{pmatrix}$$
which is highlighted in the Figure \ref{Fig:LW6} below.  In this particular case, we can generate other Littlewood polynomials with $z=1$ as a root by iterating the symmetry. Iterating once gives
$$\begin{pmatrix}
	x \\
	\tau(x)
\end{pmatrix} \mapsto \frac{1}{16}\begin{pmatrix}
	x \\
	\tau(x)
\end{pmatrix} + \begin{pmatrix}
	\frac{26}{16}-1\\
	\frac{10}{16}
\end{pmatrix}.$$
which tells us that ${\rm LP}_{26}(z)=z(z^3-z^2+z-1)=z(z^2+1)(z-1)$ has a root at $z=1$. Continued iteration of this self-symmetry will list out all of the Littlewood polynomials of the form $z(z^{2m}+z^{2(m-1)}+\cdots+z^2+1)(z-1)$.

\begin{figure}[h]
\begin{center}
\includegraphics[width=0.99\linewidth]{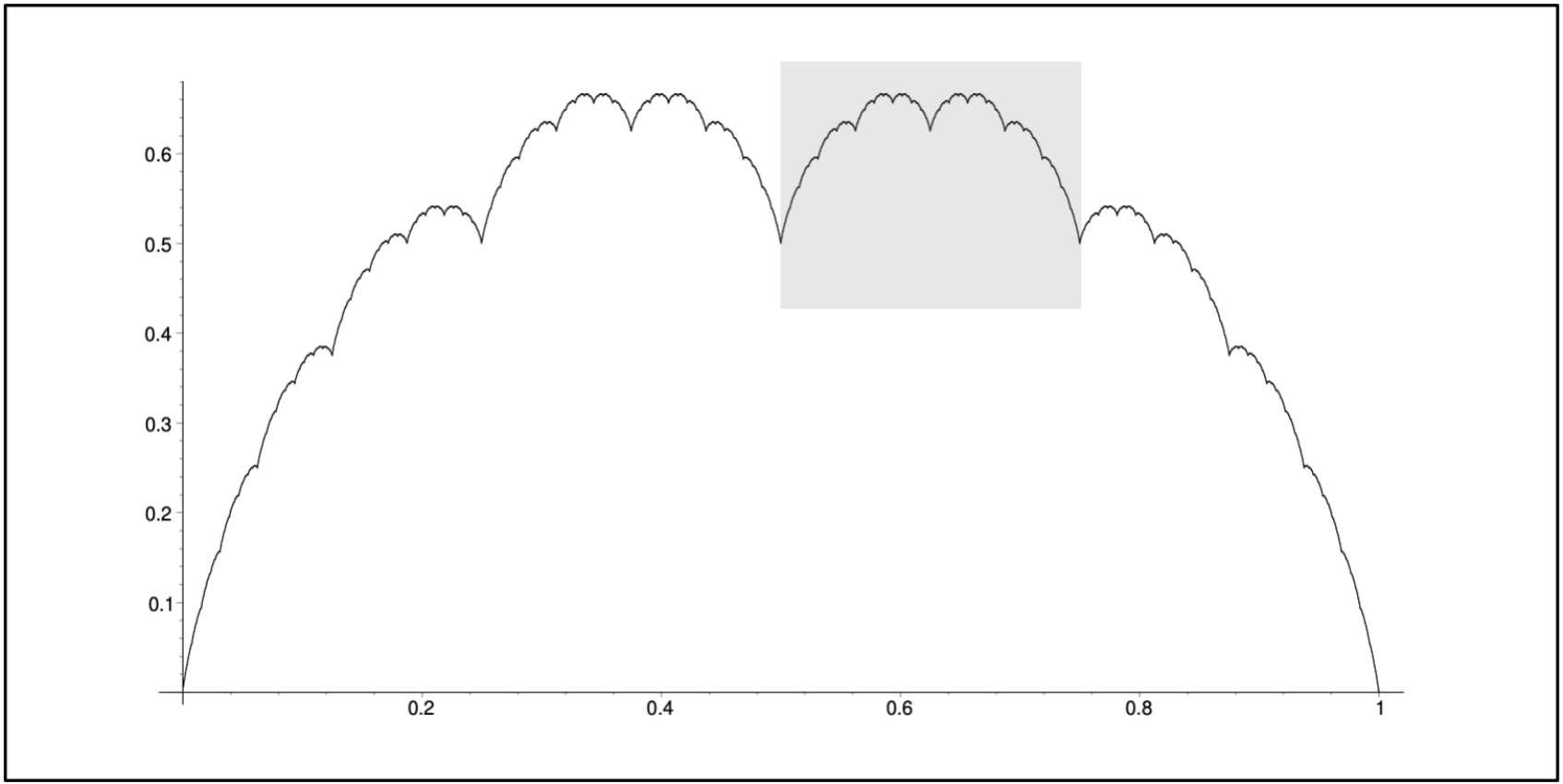}  
\end{center}
\caption{{\small The plot of the standard Takagi function $\tau$ with the self-symmetry corresponding to the Littlewood polynomial $z-1$ highlighted in grey.}}
\label{Fig:LW6}
\end{figure}

As a final remark, we highlight one property of Littlewood polynomials that become immediately clear from  the graphs of Takagi functions. Since the standard base-$2$ tent map is symmetric across the axis $x=\frac{1}{2}$, every Takagi function is also symmetric across this same axis. That is, 
$$\tau_{2,z,w}(x)=\tau_{2,z,w}(1-x).$$
In particular, if ${\rm LP}_n$ has a root at $z$, then $$\tau_{2,z,w}\hspace{-.05cm}\Big(\frac{2^{\lfloor\log_2 n\rfloor}-1-n}{2^{\lfloor\log_2 n\rfloor}}\Big)=\tau_{2,z,w}\hspace{-.05cm}\Big(\frac{n+1}{2^{\lfloor\log_2 n\rfloor}}\Big)= \tau_{2,z,w}\hspace{-.05cm}\Big(\frac{n}{2^{\lfloor\log_2 n\rfloor}}\Big)= \tau_{2,z,w}\hspace{-.05cm}\Big(\frac{2^{\lfloor\log_2 n\rfloor}-n}{2^{\lfloor\log_2 n\rfloor}}\Big).$$ Therefore, ${\rm LP}_m$ has a root at $z$ where $m=2^{\lfloor\log_2 n\rfloor}-1-n$. However, the binary expansion of $m$ is exactly the bitwise not of $n$ if we ignore the leading $1$ and ${\rm LP}_m(z)=-{\rm LP}_n(z).$ So, the symmetry of $\tau_{2,z,w}$ across the axis $x=\frac{1}{2}$ is demonstrating that multiplication by $-1$ does not affect the roots of a Littlewood polynomial. 


\subsection*{Acknowledgments}

This work was supported by the National Science Foundation under DMS-2244020. The work of M.~Coons was further supported by the David W.~and Helen E.~F.~Lantis Endowment and by Villum Fonden research grant VIL83378.

\bibliographystyle{amsplain}
\providecommand{\bysame}{\leavevmode\hbox to3em{\hrulefill}\thinspace}
\providecommand{\href}[2]{#2}

\end{document}